\documentclass[11pt]{article}
\usepackage[letterpaper,textwidth=6.60in,top=.79in,textheight=9.40in,footskip=28pt]{geometry}
\usepackage{amsmath,amssymb,amsthm}
\usepackage{booktabs,tikz}
\usepackage{microtype}
\ifdefined\stockheight\fi
\usepackage[hyperfootnotes=false,hidelinks]{hyperref}
\hypersetup{pdftitle={A proof of the Hakimi\textendash Schmeichel\textendash Thomassen conjecture on Hamiltonian cycles},
            pdfauthor={Xiaonan Liu, Zhiyu Wang, and Xingxing Yu},
            pdfkeywords={Hamiltonian cycles, planar triangulations, double wheels, Tutte paths, Tutte cycles}}
\newtheorem{theorem}{Theorem}
\newtheorem{conjecture}{Conjecture}
\newtheorem{lemma}{Lemma}[section]
\newtheorem{corollary}[lemma]{Corollary}
\renewcommand{\qedsymbol}{\rule{.55em}{.75em}}

\newcommand{\caseno}[1]{\par\medskip\noindent\textbf{Case #1.}\ }
\newenvironment{conditions}
  {\begin{enumerate}\setlength{\itemsep}{1pt}\setlength{\parsep}{0pt}
   \setlength{\parskip}{0pt}}
  {\end{enumerate}}
\newcommand{\Vfour}{V_4}
\title{A proof of the Hakimi--Schmeichel--Thomassen\\
Conjecture on Hamiltonian cycles}
\author{Xiaonan Liu\thanks{Department of Mathematics, Louisiana State
University, Baton Rouge, LA 70803, USA
(\href{mailto:xliu20@lsu.edu}{\texttt{xliu20@lsu.edu}}).}
\qquad
Zhiyu Wang\thanks{Department of Mathematics, Louisiana State
University, Baton Rouge, LA 70803, USA
(\href{mailto:zhiyuw@lsu.edu}{\texttt{zhiyuw@lsu.edu}}).\newline
Supported in part by Louisiana Board of Regents grant
\mbox{LEQSF(2024-27)-RD-A-16}.}
\qquad
Xingxing Yu\thanks{School of Mathematics, Georgia Institute of Technology, Atlanta, GA 30332, USA
(\href{mailto:yu@math.gatech.edu}{\texttt{yu@math.gatech.edu}}).\newline
Supported in part by NSF grant \mbox{DMS-2348702}.}}
\date{}
\makeatletter
\renewcommand{\@maketitle}{%
  \renewcommand{\thefootnote}{\ensuremath{\fnsymbol{footnote}}}%
  \vspace*{.15in}\nointerlineskip%
  \begingroup\centering
  {\LARGE\@title\par}
  \vskip .8em
  {\large\begin{tabular}{c}\@author\end{tabular}\par}
  \endgroup}
\makeatother
\begin{document}
\maketitle
\vspace{1.25em}

\begin{abstract}
We prove that every 4-connected planar triangulation on $n$ vertices
has at least $2(n-2)(n-4)$ Hamiltonian cycles, with equality if and
only if it is a double wheel. This settles a conjecture of Hakimi,
Schmeichel, and Thomassen [\emph{J. Graph Theory}, 1979].
\end{abstract}
\vspace{-1.25em}
\begingroup\renewcommand{\thefootnote}{}
\endgroup

\vspace*{0.5cm}
\section{Introduction}

A path or cycle in a graph $G$ is \emph{Hamiltonian} if it contains
every vertex of $G$. Let $h(G)$ denote the number of Hamiltonian
cycles in $G$, where two cycles are distinct if their edge sets
differ. A cycle $C$ in a connected graph $G$ is \emph{separating}
if $G-V(C)$ is disconnected. A \emph{planar triangulation} is a plane
graph in which every face is bounded by a triangle.

In 1931, Whitney~\cite{Whitney} proved that every 4-connected planar
triangulation is Hamiltonian. In 1956, Tutte~\cite{Tutte} extended
this result to all 4-connected planar graphs. Thomassen~\cite{Th}
proved that any two distinct vertices of a 4-connected planar
graph are joined by a Hamiltonian path.
In 1979, Hakimi, Schmeichel, and Thomassen~\cite{HST} proved that
every 4-connected planar triangulation on $n$ vertices has at least
$n/\log_2 n$ Hamiltonian cycles. A \emph{double wheel} is
obtained from a cycle of length at least four, called the \emph{rim},
by adding two nonadjacent vertices, called the \emph{centers}, and
joining each of them to every vertex of the rim. The double wheel
on $n$ vertices has exactly $2(n-2)(n-4)$ Hamiltonian cycles.

\begin{conjecture}[Hakimi, Schmeichel, and Thomassen~\cite{HST}]\label{conj:HST}
For each $n\ge6$, the double wheel is the unique 4-connected planar
triangulation on $n$ vertices with the fewest Hamiltonian cycles.
\end{conjecture}

Brinkmann, Souffriau, and Van Cleemput~\cite{BSV} improved the lower
bound for 4-connected planar triangulations on $n$ vertices to
$\frac{12}{5}(n-2)$. For such triangulations with $O(\log n)$ separating
4-cycles, Lo~\cite{Lo} obtained a lower bound of $\Omega((n/\log n)^2)$.
Liu and Yu~\cite{LY} proved a quadratic lower bound for those
with $O(n/\log n)$ separating 4-cycles. Lo and Qian~\cite{LQ} proved
an exponential lower bound for those with at most $cn$ separating
4-cycles, for some constant $c>0$. Without any restriction on the
number of separating 4-cycles, Liu, Wang, and Yu~\cite[Theorem~1.2]{LWY}
proved that every 4-connected planar triangulation on $n$ vertices
has $\Omega(n^2)$ Hamiltonian cycles. In this paper, we settle Conjecture~\ref{conj:HST}. 

\begin{theorem}\label{thm:main}
Let $G$ be a 4-connected planar triangulation on $n$ vertices.
Then $G$ has at least $2(n-2)(n-4)$ Hamiltonian cycles, with
equality if and only if $G$ is a double wheel.
\end{theorem}

Brinkmann, Souffriau, and Van Cleemput~\cite{BSV} verified
Theorem~\ref{thm:main} by computer for $n\le25$
(see also~\cite[Section~6]{BVC}). Thus any counterexample has
at least 26 vertices.

\begin{samepage}
In Section~\ref{sec:count}, we give a lower bound on $h(G)$ in
terms of equivalence classes of Hamiltonian paths.
In Section~\ref{sec:outeredge}, we prove a sharp lower bound on the
number of Hamiltonian cycles through a prescribed outer edge of a
near triangulation with no separating triangles and an induced outer
cycle of length at least four. In Sections~\ref{sec:fourcycles}
and~\ref{sec:fivecycles}, we show that in a minimum counterexample
every separating 4-cycle has exactly one vertex on one side and
every induced 5-cycle has at most three vertices on one side. In Section~\ref{sec:neighborhoods},
we use these results to give lower bounds on the number of equivalence
classes associated with certain edges. We complete the proof of
Theorem~\ref{thm:main} by a discharging argument in
Section~\ref{sec:mainproof}.\par
\end{samepage}

All graphs are finite and simple. For $X\subseteq V(G)$, let $G[X]$
denote the subgraph induced by $X$, and let
$G-X=G[V(G)\setminus X]$. We call $X$ a \emph{$k$-cut} if $|X|=k$
and $G-X$ has more components than $G$. For a subgraph $H$ of $G$,
let $G-H=G-V(H)$. We write $G-F$ for the graph obtained by deleting
an edge set $F$. We omit braces when adding or deleting a single
edge or vertex and suppress parallel edges after contraction.
Let $N_G(X)$ be the set of vertices outside $X$ with a neighbor in
$X$. We write $N_G(v)=N_G(\{v\})$, $N_G[v]=N_G(v)\cup\{v\}$, and
$d_G(v)=|N_G(v)|$. We omit the subscript when the graph is clear.
We often specify a path or cycle by listing its vertices or subpaths
in order. For vertices $x,y$ of a path $P$, let $xPy$ denote the
subpath of $P$ from $x$ to $y$. A path may consist of a single
vertex, in which case its ends coincide.
A \emph{near triangulation} is a plane graph whose infinite face is
bounded by a cycle, called its \emph{outer cycle}, and whose finite
faces are bounded by triangles. The vertices and edges of the outer
cycle are the \emph{outer vertices} and \emph{outer edges},
respectively. All other vertices are \emph{interior vertices}.
When considering the two sides of a cycle in a planar triangulation,
we regard the triangulation as drawn on the sphere. We use
\emph{disc} for the near triangulation consisting of all vertices
and edges in a closed disc bounded by a cycle. The vertices on one
side of the cycle are the interior vertices of the corresponding disc.

Recall that a planar triangulation on at least five vertices is
4-connected if and only if it has no separating triangle. Thus in
a 4-connected planar triangulation, every triangle bounds a face,
the ends of each edge have exactly two common neighbors, and the
neighbors of each vertex induce a cycle.

\section{Counting Hamiltonian cycles}\label{sec:count}

Let $G$ be a 4-connected planar triangulation. For $uv\in E(G)$,
let $H_{uv}=G-\{u,v\}$ and let $N(u)\cap N(v)=\{a,b\}$. Following
\cite{BSV,LZ}, we call $auvb$ and $avub$ the \emph{zigzag paths}
with middle edge $uv$. A \emph{switch} at $uv$ replaces one of these
paths on a Hamiltonian cycle by the other.

Let $\mathcal P_{uv}$ be the set of Hamiltonian $a$--$b$ paths in
$H_{uv}$, each directed from $a$ to $b$. For $P\in\mathcal P_{uv}$,
let $uvP$ and $vuP$ denote the Hamiltonian cycles $u\,v\,aPb\,u$
and $v\,u\,aPb\,v$, respectively. These cycles differ by a switch
at $uv$.

Fix a linear order $\prec$ on $E(G)$ for the rest of the proof.
For example, we may number the vertices of $G$ and order the edges
$ij$, $i<j$, lexicographically by $(i,j)$. For each $uv\in E(G)$,
we define two equivalence relations on $\mathcal P_{uv}$.
Two paths in $\mathcal P_{uv}$ \emph{agree} on a pair $x,y$ if
$x,y$ occur in the same order on both paths. Otherwise the paths
\emph{disagree} on the pair. Agreement on an edge means agreement
on its ends. For $P,Q\in\mathcal P_{uv}$, we write
\begin{conditions}
\item $P\sim_1 Q$ if $P,Q$ agree on all nonadjacent pairs in
$H_{uv}$ and on all its edges preceding $uv$, and
\item $P\sim_2 Q$ if $P,Q$ agree on all nonadjacent pairs in
$H_{uv}$ and on all its edges following $uv$.
\end{conditions}
Equivalently, $P\sim_1 Q$ if and only if every pair on which $P,Q$
disagree is an edge following $uv$. Similarly, $P\sim_2 Q$ if and
only if every such pair is an edge preceding $uv$.
For $\mathcal A\subseteq\mathcal P_{uv}$, let $f_i(\mathcal A)$ be
the number of equivalence classes under $\sim_i$ that meet
$\mathcal A$, and let
\[
 w(uv)=f_1(\mathcal P_{uv})+f_2(\mathcal P_{uv}).
\]

\begin{figure}[!ht]
\centering
\begin{tikzpicture}[x=1pt,y=1pt,line cap=round,line join=round,
  every node/.style={font=\small,inner sep=1.2pt},
  path edge/.style={line width=1.2pt},
  other edge/.style={black!45,line width=.55pt}]
  \foreach \name/\height in {P/31,Q/-31}{
    \begin{scope}[yshift=\height pt]
      \coordinate (a) at (0,0);
      \coordinate (c) at (43,0);
      \coordinate (r) at (72,13);
      \coordinate (s) at (72,-13);
      \coordinate (d) at (101,0);
      \coordinate (b) at (144,0);
      \node[left=15pt] at (a) {$\name$};
      \draw[line width=.85pt,densely dotted] (a)--(c) (d)--(b);
      \draw[other edge] (c)--(r)--(d)--(s)--cycle;
      \ifnum\height>0
        \draw[path edge] (c)--(r)--(s)--(d);
      \else
        \draw[path edge] (c)--(s)--(r)--(d);
      \fi
      \foreach \pt in {a,c,r,s,d,b} \fill (\pt) circle (1.65pt);
      \foreach \pt in {a,c,d,b,r} \node[above=2pt] at (\pt) {$\pt$};
      \node[below=2pt] at (s) {$s$};
    \end{scope}
  }
  \coordinate (p) at (237,31);
  \coordinate (q) at (237,-31);
  \coordinate (pp) at (343,31);
  \coordinate (qq) at (343,-31);
  \draw[path edge] (p)--node[above=2pt] {$uv$} (pp)
                   (q)--node[below=2pt] {$uv$} (qq);
  \draw[line width=.65pt] (p)--node[left=3pt] {$rs$} (q)
                          (pp)--node[right=3pt] {$rs$} (qq);
  \foreach \pt in {p,q,pp,qq} \fill (\pt) circle (1.9pt);
  \node[left=4pt] at (p)  {$uvP$};
  \node[left=4pt] at (q)  {$uvQ$};
  \node[right=4pt] at (pp) {$vuP$};
  \node[right=4pt] at (qq) {$vuQ$};
\end{tikzpicture}
\caption{Suppose that $uvP$ contains two vertex-disjoint zigzag
paths $avub$ and $crsd$, with $c,r,s,d$ in this order on $P$.
Replacing $crsd$ by $csrd$ in $P$ gives $Q$. Switching at $uv$
and $rs$ in either order gives the 4-cycle on the right.
If $uv\prec rs$, then $P\sim_1 Q$ since $P,Q$ disagree only on
$r,s$. Thus choosing one path from each class retains at most one
of the two horizontal edges.}
\label{fig:independent}
\end{figure}
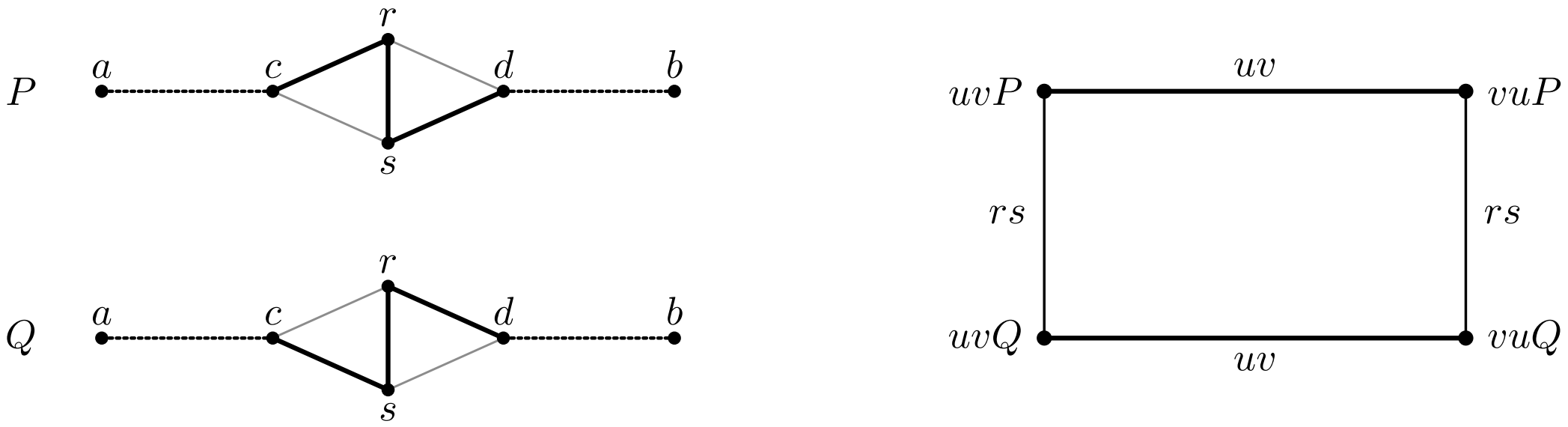

Consider the graph whose vertices are the Hamiltonian cycles of
$G$ and in which two cycles are adjacent if they differ by a switch.
Label the edge joining $uvP$ and $vuP$ by $uv$.
Figure~\ref{fig:independent} illustrates why choosing just one path
from each class under $\sim_1$ breaks the 4-cycle shown.

\begin{theorem}\label{thm:weights}
Let $G$ be a 4-connected planar triangulation. Suppose that for
each zigzag path $Q$ in $G$, some vertex of $G-Q$ has no neighbor
on $Q$. Then, for any linear order $\prec$ on $E(G)$,
$h(G)\ge 1+\frac12\sum_{e\in E(G)}w(e)$.
\end{theorem}

\begin{proof}
Let $F$ be a graph with the Hamiltonian cycles of $G$ as its vertices. For each $uv\in E(G)$,
choose one path from each equivalence class of $\mathcal P_{uv}$
under $\sim_1$. For each chosen path $P$, join $uvP$ and $vuP$ in
$F$ by an edge labeled $uv$. The two cycles $uvP, vuP$ intersect
in the path $P$ and the isolated edge $uv$. Thus they determine both $uv$ and $P$.

Suppose that $F$ contains a cycle $C$. Let $uv$ be the least label
on an edge of $C$. We show that two edges of $C$ labeled $uv$
correspond to paths in the same class under $\sim_1$.

Let $N(u)\cap N(v)=\{a,b\}$ and choose a vertex $z$ outside $auvb$
with no neighbor on this path. Since $a,b$ are the two neighbors
of $v$ on the induced cycle $G[N(u)]$ and this cycle has length at
least four, $ab\notin E(G)$. Orient each Hamiltonian cycle represented
by a vertex of $C$ so that $a,z,b$ occur in this cyclic order.
On both $uvP$ and $vuP$ we then traverse $P$ from $a$ to $b$, since
$z$ is internal to $P$. A switch interchanges two consecutive
vertices. It reverses the cyclic order of a triple if and only if
both interchanged vertices belong to the triple. Since $\{a,z,b\}$
is independent, every switch preserves the chosen orientation.

Since $uz,vz\notin E(G)$, the cyclic order of $u,v,z$ is reversed
precisely when we switch at $uv$. Traversing $C$ once restores this
order. Thus the number of edges of $C$ labeled $uv$ is positive
and even. Traverse $C$ from $vuP$ to $uvP$ along one such edge.
Let $R$ be the subpath of $C$ that starts at $uvP$ and ends just
before we traverse the next edge labeled $uv$. Let this edge join
$uvQ$ and $vuQ$, where $Q\ne P$.
The cyclic order $u,v,z$ is preserved along $R$. Of $uvQ$ and
$vuQ$, only $uvQ$ has this order. Thus $R$ ends at $uvQ$.

Let $t$ be an internal vertex of $P$. On both $uvP$ and $uvQ$,
$u$ immediately precedes $v$, so the cyclic order of $u,v,t$ is
the same. Since no edge of $R$ is labeled $uv$, this order changes
along $R$ precisely when we switch at $ut$ or $vt$. The total
number of such switches is therefore even. Since $a,b$ are the
only common neighbors of $u,v$ and $t\notin\{a,b\}$, at least
one of $ut,vt$ is absent from $G$. Hence one of the two counts
is zero, and both are even.

Suppose that $P,Q$ disagree on $x,y$. Both paths start at $a$
and end at $b$, so $x,y$ are internal vertices of $P$. Taking
$t=x$ and $t=y$ in turn, we see that the numbers of switches at
$ux$ and $uy$ along $R$ are both even. Since the cyclic order of
$u,x,y$ differs on $uvP$ and $uvQ$, the total number of switches
at $ux,uy,xy$ is odd. Hence the number of switches at $xy$ is odd.
Thus $xy\in E(G)$ and $uv\prec xy$ by the minimality of $uv$. This
gives $P\sim_1 Q$, contrary to the choice of $P,Q$.

Thus $F$ is a forest. Choosing one path from each class under
$\sim_2$ also gives a forest. Indeed, if we take the greatest
label $uv$ on a cycle, the same argument gives $xy\prec uv$
whenever $P,Q$ disagree on $x,y$, and hence $P\sim_2 Q$.
Each forest has $h(G)$ vertices, so
\[
 \sum_{uv\in E(G)} w(uv)
 =\sum_{i=1}^2\sum_{uv\in E(G)} f_i(\mathcal P_{uv})
 \le 2(h(G)-1).\qedhere
\]
\end{proof}

Thus $w(uv)$ counts the edges labeled $uv$ in the two forests,
counting common edges twice. To bound $w(uv)$ from below, we compare
the order of the ends of certain edges on paths in $\mathcal P_{uv}$.

More generally, let $\mathcal A$ be a family of linear orders on
the vertex set of a graph. Consider a list of edges
$e_1,\ldots,e_k$ satisfying the following condition.
\begin{equation}\label{eq:compare}
 \begin{gathered}
  \text{For every $j\in\{1,\ldots,k\}$, there are two orders in
  $\mathcal A$ that}\\
  \text{agree on $e_1,\ldots,e_{j-1}$ and disagree on $e_j$.}
 \end{gathered}
\end{equation}
The two orders may depend on $j$. For $j=1$, we require only that
they disagree on $e_1$.

If $\mathcal A$ is nonempty, it contains at least $k+1$ orders.
Indeed, partition $\mathcal A$ according to agreement on the first
$j$ edges. By~\eqref{eq:compare}, at least one class splits at each
step. Every subsequence also satisfies~\eqref{eq:compare}. If we
delete one order, we need omit at most one edge to preserve~\eqref{eq:compare},
since a split can be lost only when the deleted order first forms a
class by itself.

\begin{lemma}\label{lem:classes}
Let $uv\in E(G)$ and $\emptyset\ne\mathcal A\subseteq\mathcal P_{uv}$.
If $k$ edges of $H_{uv}$ can be listed so that~\eqref{eq:compare}
holds for $\mathcal A$, then
$f_1(\mathcal A)+f_2(\mathcal A)\ge k+2$.
\end{lemma}
\begin{proof}
Suppose that $\ell$ of the listed edges precede $uv$ under $\prec$.
Paths equivalent under $\sim_1$ agree on these $\ell$ edges, and
paths equivalent under $\sim_2$ agree on the remaining $k-\ell$ edges.
Applying the preceding partition argument to the two subsequences gives
$f_1(\mathcal A)\ge\ell+1$ and $f_2(\mathcal A)\ge k-\ell+1$.
\end{proof}

\begin{figure}[!htb]
\centering
\begin{minipage}[c]{.37\linewidth}
\centering
\begin{tikzpicture}[scale=0.83,yscale=1.15, every node/.style={font=\small,inner sep=.8pt},
                    line cap=round,line join=round]
  \foreach \p/\t in {x/-3,a/-1.5,v/0,b/1.5,y/3}{
    \coordinate (\p) at (\t,{0.14*(\t)^2+0.3});
  }
  \coordinate (w) at (0,1.02);
  \coordinate (u) at (0,-2.1);

  \foreach \p in {x,a,v,b,y}
    \draw[black!52,line width=.55pt] (u)--(\p);
  \draw[black!52,line width=.55pt] (a)--(v)--(b) (w)--(v);
  \draw[line width=1.05pt] (a)--(x)--(y)--(b);
  \foreach \p in {x,a,b,y}
    \draw[line width=1.05pt] (w)--(\p);

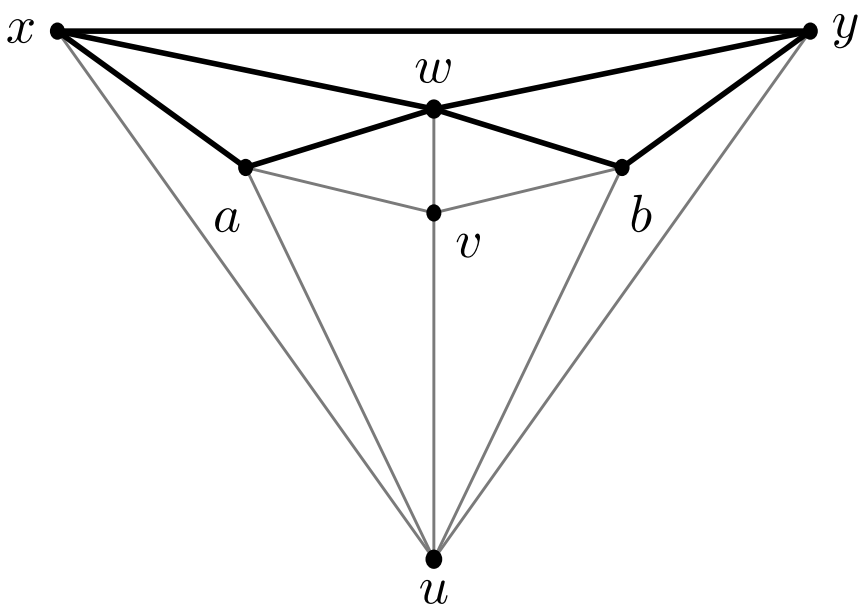
  \foreach \p in {x,a,v,b,y} \fill (\p) circle (1.7pt);
  \foreach \p in {u,w} \fill (\p) circle (1.9pt);
  \node[left=3pt] at (x) {$x$};
  \node[right=3pt] at (y) {$y$};
  \node[above=4pt] at (w) {$w$};
  \node[below=3pt] at (u) {$u$};
  \node[below=4pt,xshift=-3.5pt,text height=1.5ex] at (a) {$a$};
  \node[below=4pt,xshift=3.5pt,text height=1.5ex] at (b) {$b$};
  \node[below right=3pt] at (v) {$v$};
\end{tikzpicture}
\end{minipage}\hfill
\begin{minipage}[c]{.61\linewidth}
\centering
\renewcommand{\arraystretch}{1.18}
\begin{tabular}{@{}ccc@{}}
\toprule
Path & Earlier end of $xw$ & Earlier end of $yw$\\
\midrule
$awxyb$ & $w$ & $w$\\
$axwyb$ & $x$ & $w$\\
$axywb$ & $x$ & $y$\\
\bottomrule
\end{tabular}

\medskip
$xw\prec uv\prec yw$

\medskip
\begin{tabular}{@{}ccc@{}}
$\sim_1$ & $\{awxyb\}$ & $\{axwyb,axywb\}$\\
$\sim_2$ & $\{awxyb,axwyb\}$ & $\{axywb\}$
\end{tabular}
\end{minipage}
\caption{A double wheel with rim $vaxybv$ and centers $u,w$.
The black edges form $H_{uv}$. Its three Hamiltonian $a$--$b$ paths
agree on $x,y$. The edges $e_1=xw$ and $e_2=yw$ form a tree on
$\{x,w,y\}$ and satisfy~\eqref{eq:compare}. The first two paths
disagree on $e_1$. The last two agree on $e_1$ and disagree on
$e_2$. Here $w(uv)=2+2=4$.}\label{fig:wheel}
\end{figure}

The list $e_1,\ldots,e_k$ need not follow the fixed order $\prec$.
Two paths that disagree on a nonadjacent pair are inequivalent
under both relations. Figure~\ref{fig:wheel} illustrates Lemma~\ref{lem:classes}.

\section{Hamiltonian cycles through a prescribed outer edge}\label{sec:outeredge}

Let $st$ be an outer edge of a near triangulation $T$ with no
separating triangles and with an induced outer cycle of length at
least 4. We shall construct a spanning tree of $T-\{s,t\}$ whose edges
can be ordered to satisfy~\eqref{eq:compare} for the Hamiltonian
$s$--$t$ paths in $T$. For a wheel, take the star joining the center
to all outer vertices other than $s,t$. For each such vertex $v$,
insert the center immediately before or immediately after $v$ on the
path obtained by deleting $st$ from the rim. The two resulting paths
disagree only on the pair consisting of $v$ and the center. Hence any
ordering of the edges of the star suffices.

Let $G$ be a plane graph with outer cycle $C$. A path or cycle $D$ in
$G$ is an \emph{outer Tutte path} or an \emph{outer Tutte cycle},
respectively, if each component of $G-D$ has at most three neighbors
on $D$ and each component meeting $C$ has at most two. We use the
following two theorems both here and in Section~\ref{sec:fivecycles}.

\begin{theorem}[Thomassen~\cite{Th}]\label{thm:thomassen}
Let $G$ be a 2-connected plane graph with outer cycle $C$, and let
$x\in V(C)$, $y\in V(G)\setminus\{x\}$, and $e\in E(C)$. Then $G$ has
an outer Tutte path from $x$ to $y$ through $e$.
\end{theorem}

\begin{theorem}[Thomas and Yu~{\cite[(2.7)]{TY}}]\label{thm:ty}
Let $G$ be a 2-connected plane graph with outer cycle $C$, and let
$F\subseteq E(C)$ with $|F|\le3$. Then $G$ has an outer Tutte cycle
containing all edges of $F$.
\end{theorem}

Let $T$ be a near triangulation with outer cycle $C$. The neighbors of
a vertex $v$, taken in order around $v$, form a cycle if $v$ is an
interior vertex and a path between its two neighbors on $C$ if $v$ is
an outer vertex. Hence $T$ is 2-connected. If $\{u,v\}$ is a 2-cut of
$T$, then $v$ has a neighbor in each component of $T-\{u,v\}$ since
$T-u$ is connected. Thus deleting $u$ must disconnect the cycle or
path formed by the neighbors of $v$. It follows that $v$ is an outer
vertex and $u$ is an internal vertex of this path. By symmetry, $u$ is
also an outer vertex, so $uv$ is a chord of $C$.

Suppose that every triangle of $T$ bounds a finite face. Then each
connected subgraph $H$ of $T-C$ has at least four neighbors in $T$.
Indeed, since $H$ is connected and disjoint from $C$, it lies in a
finite face $f$ of $T-H$. The boundary of $f$ contains a cycle $R$
enclosing $H$. For each edge of $R$, the triangular face of $T$ on the
side of $f$ has its third vertex in $H$. Otherwise, the triangle would
bound $f$ in $T-H$, contradicting the fact that $f$ contains $H$. Thus
every vertex of $R$ is a neighbor of $H$, and $R$ has length at least
four since it encloses $H$.

\begin{lemma}\label{lem:outercomponents}
Let $T$ be a near triangulation with outer cycle $C$, and suppose that
every triangle of $T$ bounds a finite face. Let $D$ be an outer Tutte
path or outer Tutte cycle in $T$ with at least three vertices.
\begin{conditions}
\item Each component of $T-D$ meets $C$ and has exactly two neighbors
on $D$. These two neighbors are the ends of a chord of $C$ that cuts
off the component.
\item Let $P$ be a subpath of $C$ that is induced in $T$. If both ends
of $P$ lie on $D$, then $V(P)\subseteq V(D)$.
\end{conditions}
\end{lemma}
\begin{proof}
By the preceding observation, a component of $T-D$ disjoint from $C$
would have at least four neighbors, contrary to the outer Tutte
condition. Thus each component meets the outer cycle and
has at most two neighbors. By 2-connectivity, it has exactly two
neighbors, say $x,y$ on $D$. Since $|V(D)|\ge3$, $\{x,y\}$ is a 2-cut
of $T$, so $xy$ is a chord of $C$. As $xy$ is an outer edge of each
resulting disc, $\{x,y\}$ separates neither disc. This proves (i).

For (ii), the two neighbors on $P$ of any component of $P-D$ would be
adjacent by (i), contrary to the assumption that $P$ is induced.
\end{proof}

Using an idea of Yu~\cite[(3.3)]{YuIII}, we construct a path through
the vertices that remain after we delete an outer Tutte path or cycle
of a block. See Figure~\ref{fig:extend} for an example.

\begin{lemma}\label{lem:extend}
Let $T$ be a near triangulation in which every triangle bounds a
finite face. Let $P$ be an induced subpath of its outer cycle $C$ such
that $C-P$ is a nontrivial path in a 2-connected block $B$ of $T-P$.
Let $Q$ be an outer Tutte path or cycle in $B$ that has at least three
vertices and contains $V(C-P)$. Then
\begin{conditions}
\item $T-Q$ has a Hamiltonian path between the ends of $P$, and
\item each component of $T-(P\cup Q)$ has at most two neighbors on
$Q$, none internal to $C-P$.
\end{conditions}
\end{lemma}
\begin{proof}
By maximality, $B$ contains the disc bounded by each of its cycles,
since each such disc is disjoint from $P$. Thus every finite face of
$B$ is a face of $T$, and each outer edge of $B$ outside $C-P$ bounds
a triangle outside $B$ whose third vertex lies on $P$. By
Lemma~\ref{lem:outercomponents}(i), cutting off the discs missed by
$Q$ leaves $B[V(Q)]$. Its outer cycle consists of $C-P$ and a path
$M=x_0\ldots x_\ell$ whose internal vertices are outer vertices of $B$
with neighbors on $P$. Let $y_0,y_\ell$ be the ends of $P$ adjacent on
$C$ to $x_0,x_\ell$, respectively. All vertices of $T-Q$ lie on $P$ or
between $M$ and $P$, and none has a neighbor internal to $C-P$.

For each internal vertex $x_i$ of $M$, choose a neighbor $y_i$ on $P$.
By planarity, $y_0,\ldots,y_\ell$ occur in this order on $P$, possibly
with repetitions. The edges $x_iy_i$ divide the region between $M$ and
$P$ into discs, one for each edge $x_ix_{i+1}$ of $M$. Thus each
component of $T-(P\cup Q)$ has neighbors on $Q$ only at the ends of
one such edge. This proves (ii).

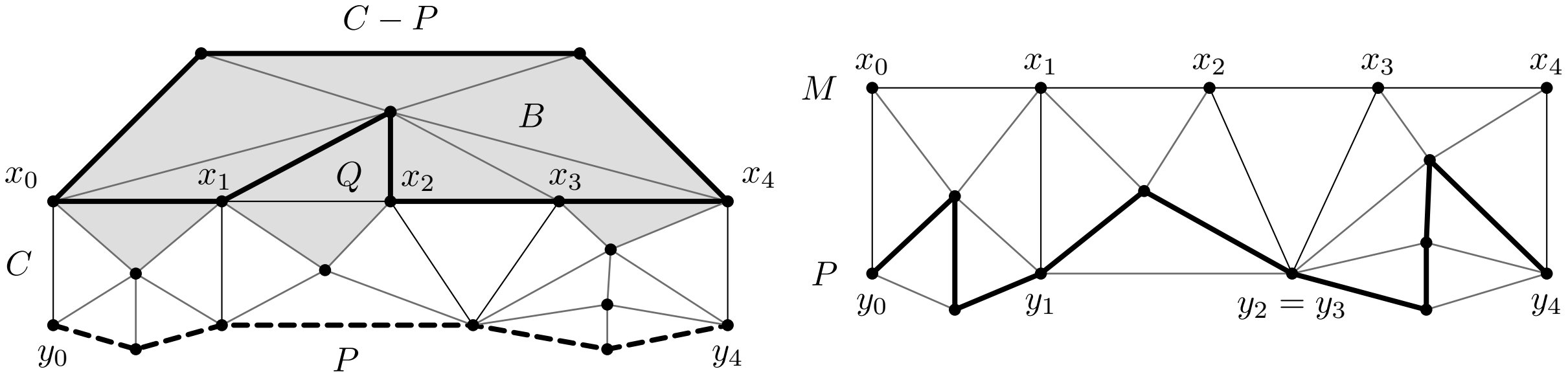
\begin{figure}[!ht]
\centering
\begin{tikzpicture}[x=1pt,y=1pt,every node/.style={font=\small,inner sep=.8pt},
  link/.style={black!57,line width=.52pt},
  heavy/.style={line width=1.5pt,line join=round,line cap=round}]
\foreach \k in {0,1}{
 \begin{scope}[xshift=\k*238pt,yshift=\k*15pt,y={(0pt,{1pt+.5pt*\k})}]
  \foreach \i in {0,...,4} \coordinate (x\i) at (49*\i,36);
  \coordinate (y0) at (0,0);   \coordinate (y1) at (49,0);
  \coordinate (y2) at (122,0); \coordinate (y3) at (y2);
  \coordinate (y4) at (196,0);
  \coordinate (p) at (24,-7);  \coordinate (q) at (161,-7);
  \coordinate (a) at (24,15);  \coordinate (b) at (79,16);
  \coordinate (c) at (162,22); \coordinate (r) at (161,6);
  \ifnum\k=0
    \coordinate (s) at (43,79); \coordinate (t) at (153,79);
    \coordinate (h) at (98,62);
    \fill[black!13] (x0)--(s)--(t)--(x4)--(c)--(x3)--(x2)
       --(b)--(x1)--(a)--cycle;
    \foreach \v in {x0,x1,x2,x3,x4,s,t} \draw[link] (h)--(\v);
    \draw[heavy] (x0)--(s)--(t)--(x4)--(x3)--(x2)--(h)--(x1)--cycle;
    \draw[heavy,dash pattern=on 4pt off 2.8pt]
       (y0)--(p)--(y1)--(y2)--(q)--(y4);
    \foreach \v in {s,t,h} \fill (\v) circle (1.8pt);
    \node at (98,89) {$C-P$}; \node at (85,-10) {$P$};
    \node at (-10,18) {$C$}; \node at (139,61) {$B$};
    \node at (86,43) {$Q$};
    \node[above left=3pt] at (x0) {$x_0$};
    \node[above right=3pt] at (x4) {$x_4$};
    \node at (47,42.4) {$x_1$};
    \node[above right=2pt] at (x2) {$x_2$};
    \node at (149,42.4) {$x_3$};
    \foreach \i in {0,4} {
      \node[below=5pt] at (y\i) {$y_\i$};}
  \else
    \draw[link] (y0)--(p)--(y1)--(y2)--(q)--(y4);
    \foreach \i in {0,...,4} \node[above=3pt] at (x\i) {$x_\i$};
    \foreach \i in {0,1,4} \node[below=5pt] at (y\i) {$y_\i$};
    \node[below=6pt] at (y2) {$y_2=y_3$};
    \node[left=9pt] at (x0) {$M$}; \node[left=9pt] at (y0) {$P$};
  \fi
  \foreach \v in {x0,x1,y1,p,y0} \draw[link] (a)--(\v);
  \foreach \v in {x1,x2,y2,y1} \draw[link] (b)--(\v);
  \foreach \v in {x3,x4,y4,y2} \draw[link] (c)--(\v);
  \foreach \v in {c,y2,q,y4} \draw[link] (r)--(\v);
  \foreach \i in {0,...,4} \draw (x\i)--(y\i);
  \draw (x0)--(x4);
  \ifnum\k=1
    \draw[heavy] (y0)--(a)--(p)--(y1)--(b)--(y2)--(q)--(r)--(c)--(y4);
  \fi
  \foreach \v in {x0,x1,x2,x3,x4,y0,y1,y2,y4,a,b,c,p,q,r}
    \fill (\v) circle (1.75pt);
 \end{scope}
}
\end{tikzpicture}
\caption{On the left, $C$ is the outer cycle of $T$ and $P$ is dashed.
The shaded block $B$ of $T-P$ contains the outer Tutte cycle $Q$ drawn
in bold. Here $M=x_0x_1x_2x_3x_4$ and $x_1x_2\notin E(Q)$. On the
right, the Hamiltonian path of $T-Q$ drawn in bold passes through all
vertices of $P$ and the four vertices strictly between $M$ and $P$.
Only three of these four vertices belong to $B$.}
\label{fig:extend}
\end{figure}

To prove (i), suppose first that $y_i\ne y_{i+1}$. By
Theorem~\ref{thm:ty}, the disc at $x_ix_{i+1}$ has an outer Tutte
cycle through $y_ix_ix_{i+1}y_{i+1}$. Since $P$ is induced, the cycle
contains all outer vertices of the disc by
Lemma~\ref{lem:outercomponents}(ii) and hence is Hamiltonian by
part~(i) of the same lemma. Deleting $x_i,x_{i+1}$ gives a path
through the remaining vertices. If $y_i=y_{i+1}$, the disc is a
triangle, and we take the trivial path $y_i$. Concatenating these
paths gives the desired Hamiltonian path in $T-Q$.
\end{proof}

In applying Lemma~\ref{lem:extend}, we fix a neighbor on $P$ for
each possible internal vertex of $M$ and a path in each resulting
disc. Each
component of $B-Q$ is cut off by a chord of the outer cycle of $B$
lying on $M$. Whenever the same component recurs, the chord determines
the same disc. Thus, as we traverse the path in $T-Q$ from a fixed end
of $P$, we encounter the vertices of that component in the same order.

For a near triangulation $T$, let $T^+$ be obtained by adding a vertex
in the infinite face and joining it to all outer vertices.

\begin{lemma}\label{lem:span}
Let $T$ be a near triangulation with an induced outer cycle $C$ of
length at least 4. Then $T$ has no separating triangle if and only if
every triangle of $T$ bounds a finite face. In this case, every outer
Tutte cycle of $T$ is Hamiltonian and $T^+$ is a 4-connected planar
triangulation.
\end{lemma}
\begin{proof}
Since $C$ is induced, each triangle of $T$ meets $C$ in at most two
consecutive vertices. Thus a triangle not bounding a finite face
separates a vertex in its interior from a vertex of $C$. Conversely,
suppose that every triangle of $T$ bounds a finite face. Every
triangle of $T^+$ containing the new vertex is facial since $C$ is
induced. Hence $T^+$ is 4-connected. For each triangle $A$ of $T$,
$C-A$ is connected and contains all remaining neighbors of the new
vertex. Thus $T-A$ is connected since $T^+-A$ is connected. Finally,
as $C$ has no chord, every outer Tutte cycle of $T$ is Hamiltonian by
Lemma~\ref{lem:outercomponents}(i).
\end{proof}

Let $st$ be an outer edge of a near triangulation $T$. For each outer
Tutte cycle $D$ through $st$, order $V(T)$ as follows. List the
vertices of $D-st$ from $s$ to $t$. Place the vertices of each
component of $T-D$ either before $s$ or after $t$. Whenever the same
component occurs for different cycles, place it at the same end and
order its vertices in the same way. Let $\mathcal A$ consist of the
resulting orders, one for each $D$.

\begin{lemma}\label{lem:order}
Let $T$ be a near triangulation in which every triangle bounds a
finite face. Let $st$ be an outer edge and $r$ the third vertex of the
finite face incident with $st$. For any family $\mathcal A$ of orders
obtained as above, $T$ has a spanning forest with three components
containing $s,t,r$, respectively, whose edges can be ordered to
satisfy~\eqref{eq:compare} for $\mathcal A$.
\end{lemma}
\begin{proof}
We use induction on $|V(T)|$. For a triangle, take the forest with no
edges. Let $C$ be the outer cycle of $T$ and assume $|V(T)|\ge4$.

\caseno{1}$C$ has a chord.

Choose a chord $ab$ so that the disc $L$ cut off by $ab$ away from
$st$ is minimal under inclusion. By minimality, its outer cycle is
induced. Let $T_0$ be the disc on the other side of $ab$. Every outer
Tutte cycle of $T_0$ through $st$ is also an outer Tutte cycle of $T$.
Indeed, if both $a,b$ lie on the cycle, the new component has just
these two neighbors. Otherwise, the component meeting $\{a,b\}$ is
enlarged by $V(L)\setminus\{a,b\}$ without gaining neighbors on the
cycle. Since this enlargement is the same whenever the component
recurs, the orders restricted to $V(T_0)$ still satisfy the rule for
omitted components. Induction therefore gives the required forest in
$T_0$.

By Theorem~\ref{thm:ty}, fix an outer Tutte cycle of $T_0$ through
$st,ab$. We may assume that $a$ precedes $b$ on the path from $s$ to
$t$. Replace $ab$ by any Hamiltonian $a$--$b$ path of $L$. The
resulting cycle is an outer Tutte cycle of $T$. The orders before and
after the replacement agree on every edge of $T_0$, since the other
omitted components are unchanged and no edge joins two of them. Let
$x$ be the third vertex of the finite face of $L$ incident with $ab$.
Before the replacement, $x$ precedes $s$ or follows $t$. After the
replacement, $x$ lies between $a$ and $b$. Append $ax$ in the first
case and $bx$ in the second.

By Lemma~\ref{lem:span}, if $L$ has at least four vertices, then
every outer Tutte cycle of $L$ is Hamiltonian. The same holds for
a triangle. Apply induction to $L$ with prescribed edge $ab$.
The vertices $a,b$ are isolated in the resulting forest since
their positions are fixed. Append the edges of the
remaining tree on $L-\{a,b\}$ in the order given by induction. All
replacements agree on the preceding edges, and the new tree is joined
to just one component of the forest of $T_0$.

\caseno{2}$C$ is induced.

By Lemma~\ref{lem:span}, $\mathcal A$ consists of the orders induced
by Hamiltonian $s$--$t$ paths. We first construct a spanning tree of
$T-C$ satisfying~\eqref{eq:compare}. Start with the single vertex $r$.
All other interior vertices lie inside the disc bounded by $srt$ and
$C-st$. At each step, we cover the remaining vertices of $T-C$ by
pairwise disjoint open discs. Each disc is bounded by a path $wub$ and
a $w$--$b$ subpath of $C-st$, and $u$ is the only vertex of the tree
in the closed disc. The vertices $w,u,b$ depend on the disc.
Initially, $wub=srt$.

Split each such disc along all chords incident with $u$. If vertices
of $T-C$ remain outside the tree, choose a resulting disc $J$ with an
interior vertex. Label its boundary as above, with $w$ preceding $b$
on $C-st$ from $s$ to $t$. To extend the tree at $u$, we adapt an
argument of Thomas and Yu~\cite[(3.2)]{TY}. In the disc on the other
side of $wub$, fix an outer Tutte cycle through $wu,ub,st$ by
Theorem~\ref{thm:ty}. It is Hamiltonian by
Lemma~\ref{lem:outercomponents}, since the outer $b$--$w$ path
avoiding $u$ is induced in this disc. Deleting $st$ gives an $s$--$t$
path that, by planarity, traverses $wub$ in this order. Replacing
$wub$ by any Hamiltonian $w$--$b$ path in $J$ preserves the order of
the vertices of the tree, since $u$ remains between $w$ and $b$. See
Figure~\ref{fig:firstdisc}.

\begin{figure}[!ht]
\centering
\begin{tikzpicture}[x=1pt,y=1pt,every node/.style={font=\small,inner sep=.7pt},
    link/.style={line width=.5pt,black!55},
    path edge/.style={line width=1.55pt,line join=round,line cap=round}]
\foreach \i in {0,1,2}{
 \begin{scope}[xshift=\i*159pt]
  \foreach \p/\X/\Y in {s/26/92,t/94/92,a/0/54,d/120/54,
    w/14/16,p/60/0,b/106/16,r/60/70,u/60/44,v/60/18}
    \coordinate (\p) at (\X,\Y);
  \ifnum\i=0
    \fill[black!12] (a)--(r)--(d)--(b)--(p)--(w)--cycle;
  \else
    \fill[black!15] (w)--(u)--(b)--(p)--cycle;
  \fi
  \draw[link] (a)--(r)--(d) (s)--(r)--(t)
     (a)--(u)--(d) (w)--(u)--(b) (w)--(v)--(b) (u)--(v)--(p);
  \draw[line width=.65pt] (s)--(a)--(w)--(p)--(b)--(d)--(t)--cycle;
  \ifnum\i=0
    \draw[path edge] (a)--(r)--(d);
    \draw[link] (r)--(u);
    \node at (5,81) {$C$};
  \else
    \draw[line width=1.05pt,dash pattern=on 3pt off 2.5pt] (r)--(u);
    \draw[path edge] (s)--(a)--(w) (b)--(d)--(r)--(t);
    \ifnum\i=1
      \draw[path edge] (w)--(u)--(b);
    \else
      \draw[path edge] (w)--(u)--(v)--(p)--(b);
    \fi
    \node at (43,25) {$J$};
  \fi
  \foreach \p in {s,t,a,d,w,p,b,r,u,v} \fill (\p) circle (1.8pt);
  \foreach \p in {s,t} \node[above=3pt] at (\p) {$\p$};
  \node[left=3pt] at (a) {$a$}; \node[right=3pt] at (d) {$d$};
  \node[below left=2pt] at (w) {$w$};
  \node[below right=2pt] at (b) {$b$};
  \node[below=3pt] at (p) {$w'$};
  \node[above=3pt] at (r) {$r$};
  \node[above right=3pt] at (u) {$u$};
  \node[above right=3pt] at (v) {$v$};
 \end{scope}
}
\end{tikzpicture}
\caption{On the left, splitting the first disc along $ra$ and $rd$
leaves just one disc with interior vertices. Its boundary consists of
$ard$ and $aww'bd$. In the middle, the tree consists of the dashed
edge $ru$ and $J$ is the shaded disc bounded by $wub$ and $ww'b$.
Deleting $st$ from the cycle $sawubdrts$ gives the bold path. On the
right, we replace $wub$ by $wuvw'b$. The alternative path $ww'vub$
reverses the order of $u,v$, while $u$ still precedes $r$.}
\label{fig:firstdisc}
\end{figure}
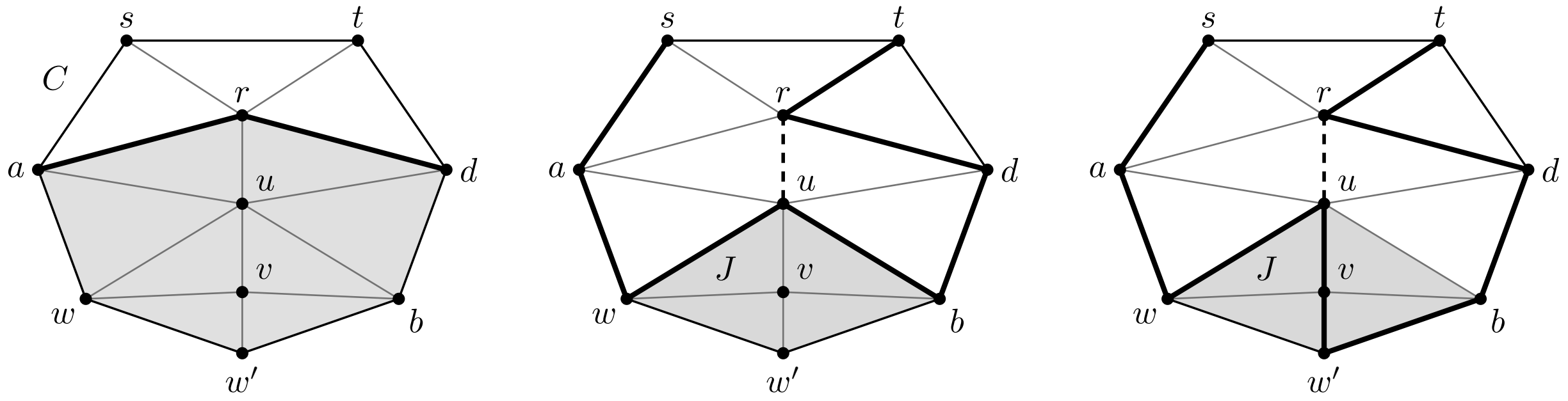

Write the outer $w$--$b$ path of $J$ avoiding $u$ as $wP$, where $P$
starts at $w'$. Both outer $w$--$b$ paths are induced, since an edge
$wb$ in $J$ would give a triangle enclosing an interior vertex. On the
path induced by $N_J(w)$ from $u$ to $w'$, let $v$ be the first vertex
after $u$ with a neighbor $c$ on $P$. The third vertex of the finite
face of $J$ at $ww'$ is interior to $J$ and adjacent to $w'$, so such
a $v$ exists. Let $z$ be the immediate predecessor of $v$. We may have
$z=u$. The path $wvc$ divides $J$ into discs $J_1,J_2$ containing
$wu,ww'$, respectively. See Figure~\ref{fig:block}. In $J_2$, fix an
outer Tutte $w$--$c$ path through $wv$ by Theorem~\ref{thm:thomassen}.
It is Hamiltonian since either $J_2$ is a triangle or both outer
$w$--$c$ paths are induced.

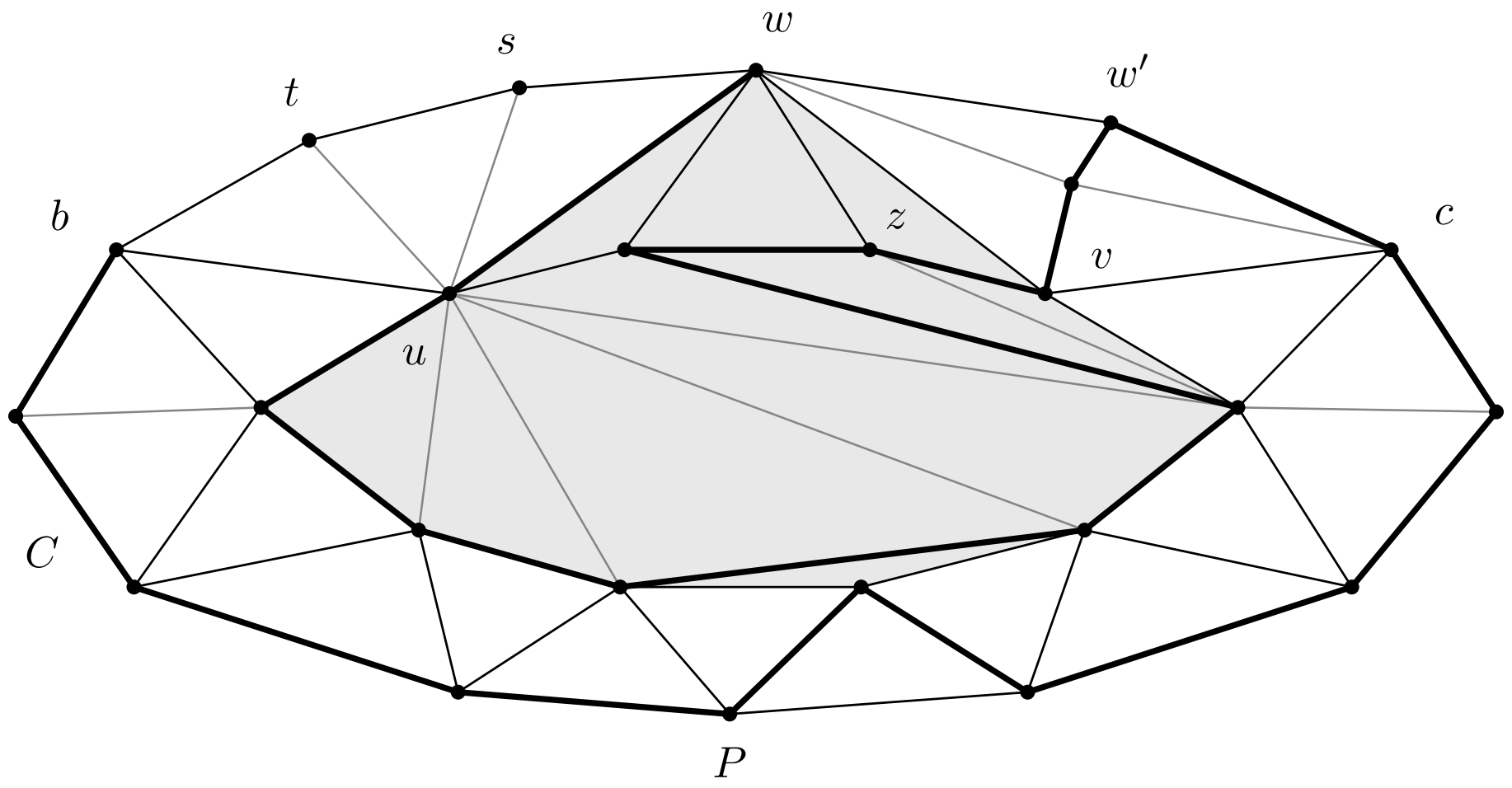
\begin{figure}[ht]
\centering
\begin{tikzpicture}[x=1pt,y=1pt,line width=.52pt,
                    every node/.style={font=\small,inner sep=0pt}]
  \foreach \v/\x/\y in {
    b/40/120,t/84/145,s/132/157,w/186/161,p/267/149,k/331/120,j/258/135,
    v1/355/83,v2/322/43,v3/248/19,v4/180/14,v5/118/19,v6/44/43,v7/17/82,
    u/116/110,a/156/120,z/212/120,v/252/110,d/296/84,
    e/261/56,f/210/43,g/155/43,h/109/56,i/73/84}
    \coordinate (\v) at (\x,\y);
  \fill[black!9] (u)--(w)--(v)--(d)--(e)--(f)--(g)--(h)--(i)--cycle;
  \draw[black!48,line width=.48pt] (t)--(u)--(s) (p)--(j)--(v) (w)--(j)--(k) (d)--(v1) (i)--(v7)
    (a)--(d)--(z) (u)--(d) (u)--(e) (u)--(g) (u)--(h);
  \draw (b)--(t)--(s)--(w)--(p)--(k)--(v1)--(v2)--(v3)--(v4)--(v5)--(v6)--(v7)--cycle;
  \draw (u)--(a)--(z)--(v)--(d)--(e)--(f)--(g)--(h)--(i)--cycle;
  \draw (b)--(u)--(w)--(v) (a)--(w)--(z) (v)--(k)
    (k)--(d)--(v2)--(e)--(v3)--(f)--(v4)--(g)--(v5)--(h)--(v6)--(i)--(b);
  \draw (e)--(g);
  \draw[line width=1.38pt,line join=round,line cap=round] (w)--(u)--(i)--(h)--(g)--(e)--(d)--(a)--(z)--(v)
    (v)--(j)--(p)--(k)--(v1)--(v2)--(v3)--(f)--(v4)--(v5)--(v6)--(v7)--(b);
  \foreach \i in {b,t,s,w,p,k,j,v1,v2,v3,v4,v5,v6,v7,u,a,z,v,d,e,f,g,h,i}
    \fill (\i) circle (1.7pt);
  \foreach \lab/\x/\y in {
    b/27/128,t/80/156,s/129/167,w/191/172,w'/271/161,
    u/108/96,z/218/127,v/265/118,P/180/3,C/23/51,c/343/128}
    \node at (\x,\y) {$\lab$};
\end{tikzpicture}
\caption{Here $u=r$, $J$ lies below $wub$, and $H$ is shaded. The path
$wvc$ separates $J_1$ from $J_2$. The $w$--$b$ path drawn in bold
follows $D-wv$, then crosses $J_2$ from $v$ to $c$, and finishes in
$J_1-D$.}
\label{fig:block}
\end{figure}

Let $H$ be the block of $J_1-V(cPb)$ containing $wu$. It contains all
triangles incident with $w$ in $J_1$. By maximality, each edge of the
outer $v$--$u$ path of $H$ avoiding $w$ bounds a triangle outside $H$
whose third vertex lies on $cPb$. If a chord of the outer cycle of $H$
joined $w$ to $x$, then $x$ would occur strictly between $u$ and $v$
in the order about $w$ and have a neighbor on $cPb$, contrary to the
choice of $v$.

Let $D$ be any outer Tutte cycle of $H$ through $wv$. If $D$ misses a
neighbor of $w$, then by Lemma~\ref{lem:outercomponents}(i) the chord
cutting off the component containing that neighbor is incident with
$w$, a contradiction. Hence $D$ contains all neighbors of $w$ in $H$,
including $u$ and $z$. Deleting $V(cPb)$ from the outer cycle of $J_1$
leaves $vwu$. Apply Lemma~\ref{lem:extend}(i) to $J_1$ with outer path
$cPb$ and block $H$ to obtain a Hamiltonian $c$--$b$ path in $J_1-D$.
Follow $D-wv$ from $w$ to $v$, then the $v$--$c$ path obtained by
deleting $w$ from the fixed path in $J_2$, and finally the $c$--$b$
path in $J_1-D$. Restricted to $V(H)$, the resulting Hamiltonian
$w$--$b$ path lists the vertices of $D-wv$ from $w$ to $v$, followed
by the vertices of $H-D$. The order within each component is the same
whenever that component recurs, by the choices made after
Lemma~\ref{lem:extend}.

Since $b\notin V(H)$, applying induction to $H$ with prescribed edge
$wv$ gives a spanning forest with $w,v,z$ in distinct components. As
$w$ is always first, it is isolated in the forest. Deleting $w$ and
adding $zv$ gives a tree on $H-w$. Append $zv$ first, followed by the
edges in the order given by induction. To justify this choice, observe
that $z$ precedes $v$ on every path just constructed. To reverse this
order, take an outer Tutte $w$--$b$ path in $J$ through $ww'$ by
Theorem~\ref{thm:thomassen}. It is Hamiltonian since both outer
$w$--$b$ paths are induced. Deleting $w$ exposes the path of its
neighbors from $w'$ through $v,z$ to $u$. By planarity, $v$ therefore
precedes $z$.

Adjoin the tree on $H-w$ at $u$. The triangles along the outer
$v$--$u$ path of $H$ leave between $H$ and $cPb$ only discs bounded by
a subpath of $cPb$ and two edges from a single vertex of $H-w$. These
discs and $J_2$, which meets the enlarged tree only at $v$, are of the
required form. Each step adds at least one vertex, since $v$ is new.
Repeating the argument therefore gives a spanning tree of $T-C$.

Finally, let $p\in V(C)\setminus\{s,t\}$. The outer cycle of $T-p$
consists of the induced paths $C-p$ and $R=T[N_T(p)]$. By
Theorem~\ref{thm:ty}, $T-p$ has an outer Tutte cycle through $st$ and
the two end edges of $R$. It contains the ends of both induced paths,
so it is Hamiltonian. By planarity, the vertices of $R$ occur in order
on the cycle. Insert $p$ on one or the other end edge of $R$ and
delete $st$. The two orders agree on $V(T)\setminus\{p\}$ and disagree
on $p,x$ for each interior neighbor $x$ of $p$. For each $p$, choose
one such $x$ and append $px$. These edges attach the remaining
vertices as leaves and complete the proof.
\end{proof}

\begin{corollary}\label{cor:outeredge}
Let $T$ be a near triangulation in which every triangle bounds a
finite face. Then each outer edge of $T$ lies on at least $|V(T)|-2$
outer Tutte cycles. In particular, if $T$ has no separating triangles
and its outer cycle is induced and has length at least four, then each
outer edge lies on at least $|V(T)|-2$ Hamiltonian cycles.
\end{corollary}
\begin{proof}
The forest in Lemma~\ref{lem:order} has $|V(T)|-3$ edges. Hence,
by~\eqref{eq:compare}, at least $|V(T)|-2$ distinct orders arise from
outer Tutte cycles through the prescribed edge. The second assertion
follows from Lemma~\ref{lem:span}.
\end{proof}

The bound is sharp for wheels. Indeed, if $T$ is a wheel with rim $C$
and $st\in E(C)$, then its Hamiltonian cycles through $st$ are
obtained by replacing any one of the $|V(C)|-1$ edges of $C-st$ by a
path of length two through the center.

\section{Vertices of degree 4 and separating 4-cycles}\label{sec:fourcycles}

Let $F(n)=2(n-2)(n-4)$, the number of Hamiltonian cycles in the double
wheel on $n$ vertices. If $G$ is a counterexample of minimum order to
Theorem~\ref{thm:main}, then $n=|V(G)|\ge26$, $G$ is not a double
wheel, and $h(G)\le F(n)$. We first count Hamiltonian cycles obtained
by joining paths on opposite sides of an induced 4-cycle or 5-cycle.

Let $A$ be a near triangulation with outer cycle $C$. For distinct
$x,y\in V(C)$, let $p_A(x,y)$ denote the number of Hamiltonian
$x$--$y$ paths in $A-(V(C)\setminus\{x,y\})$. Thus the internal
vertices of each such path are precisely the vertices of $A-C$.

\begin{lemma}\label{lem:separatingcycle}
Let $G$ be a minimum counterexample to Theorem~\ref{thm:main}, let $C$
be an induced 4-cycle or 5-cycle of $G$, and let $A,B$ be the two
discs bounded by $C$. Then, for some distinct $x,y\in V(C)$, either
$p_A(x,y)\le1$ or $p_B(x,y)\le1$.
\end{lemma}
\begin{proof}
Suppose otherwise. For each pair of distinct vertices $x,y$ of $C$,
fix two $x$--$y$ paths counted by $p_A(x,y)$ and two counted by
$p_B(x,y)$. Let $k=|V(C)|$, $a=|V(A-C)|$, and $b=|V(B-C)|$. Then
$a,b\ge2$, since otherwise there would be at most one such path on one
side of $C$. By Lemma~\ref{lem:span}, $A^+$ and $B^+$ are 4-connected
planar triangulations, each with fewer vertices than $G$. Let $v$ be
the vertex added to $B$ to obtain $B^+$. For each Hamiltonian cycle of
$B^+$, let $x,y$ be the neighbors of $v$ on that cycle. Replace $xvy$
by either of the two fixed $x$--$y$ paths in $A$. This gives $2h(B^+)$
distinct Hamiltonian cycles of $G$. Indeed, the vertices of $A-C$
occur consecutively on each new cycle, and replacing this subpath by
$v$ recovers the original cycle.

Interchanging the roles of $A,B$ gives $2h(A^+)$ Hamiltonian cycles of
$G$. On any cycle counted twice, the vertices of $A-C$ occur
consecutively, as do those of $B-C$. Contracting these two subpaths
gives a Hamiltonian cycle of the double wheel with rim $C$, since $C$
is induced and no edge joins $A-C$ to $B-C$. Each cycle of the double
wheel arises from at most four such cycles of $G$. Indeed, it
determines the ends of the path on each side, and we fixed only two
paths for each pair of ends. Since $n=a+b+k$, the minimality of $G$
gives the contradiction
\begin{align*}
 h(G)-F(n)&\ge 2F(a+k+1)+2F(b+k+1)-4F(k+2)-F(n)\\
 &=2(a-b)^2+4(k-1)(a+b)-2k^2-4k+8>0.\qedhere
\end{align*}
\end{proof}

The lemma numbers in the next two citations refer to the arXiv
versions of the papers.

\begin{lemma}[Liu and Yu~{\cite[Lemmas~2.8 and~2.10]{LY}}]\label{lem:ly}
Let $A$ be a near triangulation with no separating triangles and with
an induced outer 4-cycle $C$. Then $p_A(x,y)\ge1$ for any distinct
$x,y\in V(C)$.
\end{lemma}

In fact, Liu and Yu obtain at least two such paths unless
$A-(V(C)\setminus\{x,y\})$ is itself an $x$--$y$ path when $x,y$ are
opposite on $C$, or an outerplanar near triangulation when
$xy\in E(C)$. In the latter case, deleting $xy$ from its outer cycle
gives a Hamiltonian $x$--$y$ path.

\begin{lemma}[Liu, Wang, and Yu~{\cite[Lemma~2.3]{LWY}}]\label{lem:lwy}
Let $A$ be a near triangulation with no separating triangles and with
an induced outer 4-cycle $C$. If $|V(A)|\ge6$ and no two interior
vertices of degree 4 are adjacent, then $p_A(x,y)\ge2$ for any
distinct $x,y\in V(C)$.
\end{lemma}

In proving their quadratic lower bound, Liu, Wang, and Yu~\cite{LWY}
contracted an edge joining two vertices of degree 4. Following a
suggestion of Liu~\cite[Section~5.1]{Liu}, we compare the decrease in
the number of Hamiltonian cycles under this contraction with
$F(n)-F(n-1)=4n-14$.

\begin{lemma}\label{lem:contraction}
Let $G$ be a 4-connected planar triangulation on $n\ge7$ vertices, and
let $uv\in E(G)$ with $d(u)=d(v)=4$. Let $G'$ be obtained by
contracting $uv$ in $G$. Then $G'$ is a 4-connected planar
triangulation and $h(G)-h(G')\ge4n-14$, with equality if and only if
$G$ is a double wheel.
\end{lemma}
\begin{proof}
Let $b,d$ be the common neighbors of $u,v$. Each of $u,v$ has a unique
neighbor outside $\{u,v,b,d\}$, which is adjacent to both $b$ and $d$.
These two neighbors are distinct since $u,v$ have just two common
neighbors. They are also nonadjacent. Otherwise, the six vertices
would induce the octahedron, all of whose triangles are facial in $G$,
contrary to $n\ge7$. Thus the neighbors of the contracted vertex
induce a 4-cycle. Hence $G'$ has no separating triangle and is
4-connected.

Each Hamiltonian cycle of $G'$ extends uniquely to a Hamiltonian cycle
of $G$ through $uv$, unless the neighbors of the contracted vertex on
the cycle are $b,d$. In that case, the two extensions contain $buvd$
and $bvud$, respectively. Thus $h(G)-h(G')$ counts the Hamiltonian
cycles of $G$ avoiding $uv$ or containing $buvd$.

List the common neighbors of $b,d$ in cyclic order about $b$ as
$x_0=u,x_1,\ldots,x_m=v$, where $m\ge3$. For $0\le i<m$, let $D_i$ be
the disc bounded by $x_i b x_{i+1}d x_i$ containing no other $x_j$,
and let $t_i$ be the number of its interior vertices. Thus
$t_0=t_{m-1}=0$ and $n=m+3+\sum_i t_i$.

Whenever $t_i>0$, the boundary of $D_i$ is induced, so by
Lemma~\ref{lem:ly} we may fix a path counted by $p_{D_i}(x,y)$ for
each pair of distinct boundary vertices $x,y$. For $0\le i<m$, let
$R_i$ be the edge $x_ix_{i+1}$ if $t_i=0$, and the fixed Hamiltonian
$x_i$--$x_{i+1}$ path in $D_i-\{b,d\}$ otherwise. Then
\[
 R:=R_0\cup R_1\cup\cdots\cup R_{m-1}
\]
is a Hamiltonian $u$--$v$ path in $G-\{b,d\}$ on which
$x_0,x_1,\ldots,x_m$ occur in this order.

Let $(p,q)$ be either ordering of $b,d$. For $0\le j<m$, let $(a,c)$
be either ordering of $x_j,x_{j+1}$. Appending $cp$ to $R_j$ gives a
Hamiltonian $a$--$p$ path in $D_j-q$. If we do not prescribe the last
edge, there are at least $1+t_j$ such paths. Indeed, if $t_j>0$, the
outer cycle of $D_j-q$ consists of $apc$ and the path induced by the
neighbors of $q$ in $D_j$. This outer cycle is induced since $p,q$
have no common neighbor inside $D_j$. By
Corollary~\ref{cor:outeredge}, deleting $ap$ from the Hamiltonian
cycles through $ap$ gives at least $|V(D_j-q)|-2=1+t_j$ such paths.

To count Hamiltonian cycles avoiding $uv$, delete the edges and
internal vertices of $R_i$ from $R$. Join the remaining paths $uRx_i$
and $x_{i+1}Rv$ through $p,q$ as follows.
\[
\begin{array}{ll}
 uRx_i\,p\,vRx_{i+1}\,q\,u & (1\le i<m),\\
 uRx_i\,p\,x_{i+1}Rv\,q\,u & (0\le i<m-1).
\end{array}
\]
If $t_i>0$, replace $x_{i+1}q$ in the first line and $x_ip$ in the
second by the corresponding fixed paths through the interior of $D_i$
with the same ends. In the first line, replace $R_{i-1}+x_ip$ by any
Hamiltonian $x_{i-1}$--$p$ path in $D_{i-1}-q$. In the second, replace
$R_{i+1}+px_{i+1}$ by any Hamiltonian $p$--$x_{i+2}$ path in
$D_{i+1}-q$. Varying the dashed paths in
Figure~\ref{fig:contraction}(a) and~(b) gives at least $1+t_{i-1}$ and
$1+t_{i+1}$ cycles, respectively.

\begin{figure}[!ht]
\centering
\begin{tikzpicture}[x=1pt,y=1pt,every node/.style={font=\small,inner sep=.6pt},
  edge/.style={line width=.5pt,black!65},
  path/.style={line width=1.55pt,line cap=round,line join=round},
  choice/.style={path,dash pattern=on 3pt off 2.4pt}]
\foreach \j/\letter in {0/a,1/b,2/c}{
 \begin{scope}[xshift=\j*158pt]
  \coordinate (p) at (0,41);   \coordinate (q) at (0,-41);
  \coordinate (u) at (-63,0);  \coordinate (v) at (63,0);
  \coordinate (l) at (-37,0);  \coordinate (r) at (37,0);
  \coordinate (a) at (-24,0);  \coordinate (c) at (24,0);
  \fill[black!11] (a)--(p)--(c)--(q)--cycle;
  \foreach \w in {u,a,c,v} \draw[edge] (p)--(\w)--(q);
  \draw[path] (q)--(u)--(l) (r)--(v);
  \ifnum\j=0
    \draw[choice] (l)--(a)--(p);
    \draw[path] (p)--(v) (r)--(c) .. controls (2,9) and (0,-3) .. (q);
  \else
    \draw[path] (l)--(a) .. controls (-2,-9) and (0,3) .. (p);
    \ifnum\j=1
      \draw[choice] (p)--(c)--(r);
      \draw[path] (v)--(q);
    \else
      \draw[path] (p)--(v) (r)--(c)--(q);
    \fi
  \fi
  \fill (-47,0)--(-53,2.6)--(-53,-2.6)--cycle;
  \ifnum\j=1
    \fill (53,0)--(47,2.6)--(47,-2.6)--cycle;
  \else
    \fill (47,0)--(53,2.6)--(53,-2.6)--cycle;
  \fi
  \foreach \w in {p,q,u,v,l,r,a,c} \fill (\w) circle (1.8pt);
  \node[above=2pt] at (p) {$p$}; \node[below=2pt] at (q) {$q$};
  \node[left=2.5pt] at (u) {$u$}; \node[right=2.5pt] at (v) {$v$};
  \node at (-29,8) {$x_i$}; \node at (32,8) {$x_{i+1}$};
  \ifnum\j=0 \node at (-33,-7.5) {$x_{i-1}$}; \fi
  \ifnum\j=1 \node at (33,-7.5) {$x_{i+2}$}; \fi
  \node at (0,-62) {(\letter)};
 \end{scope}
}
\end{tikzpicture}
\caption{The two families of cycles in Lemma~\ref{lem:contraction} and
the additional cycle in (c), shown for $1<i<m-2$ and $t_i>0$. The
dashed paths in (a) and (b) are chosen in $D_{i-1}-q$ and $D_{i+1}-q$,
respectively. The curved path contains all interior vertices of the
shaded disc $D_i$.}
\label{fig:contraction}
\end{figure}
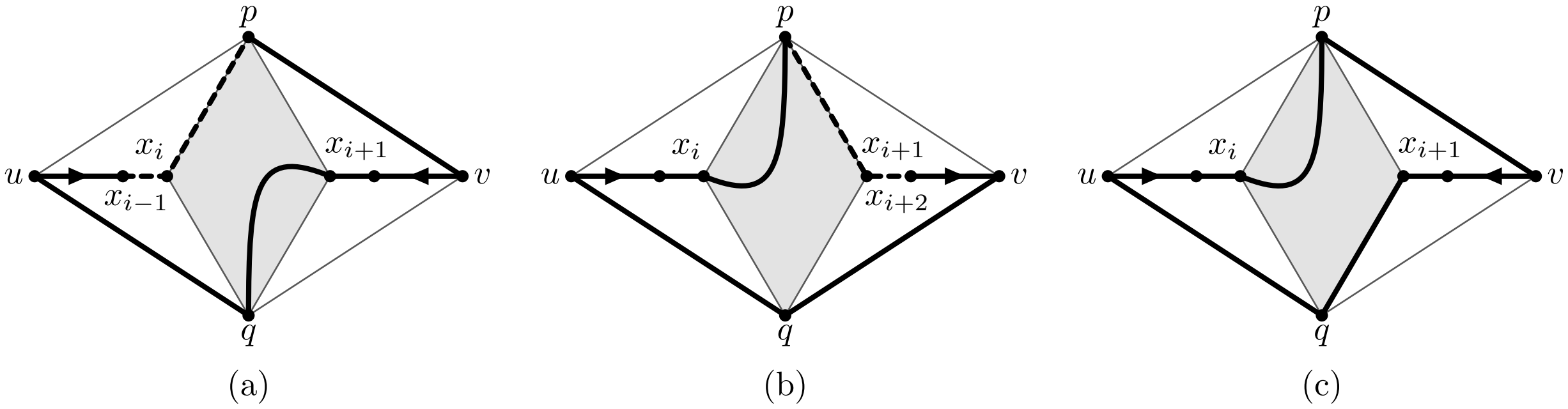

To see that the cycles are distinct, restrict their cyclic orders to
$b,d,x_0,\ldots,x_m$. Among the pairs $x_j,x_{j+1}$, the only
nonconsecutive pair is $x_i,x_{i+1}$. Thus $i$ is determined. If
$i>0$, read the cyclic order starting with $u,x_1$. Then $p$ follows
$x_i$. When both lines apply, the vertex following $p$ is $v$ in the
first and $x_{i+1}$ in the second. If $i=0$, only the second line
applies, and $p$ is the common neighbor of $u,x_1$ in this cyclic
order. Thus the cycle determines the line, $i$, $p$, and the chosen
Hamiltonian path.

As $t_0=t_{m-1}=0$, each line gives at least $m-1+\sum_j t_j$ cycles
for each ordering of $b,d$. Joining $buvd$ to $x_1Rx_{m-1}$ in either
direction gives two further cycles. Hence
\[
 h(G)-h(G')\ge4\Big(m-1+\sum_j t_j\Big)+2=4n-14.
\]
If $t_i>0$ for some $i$, then $1\le i\le m-2$. In the first line, keep
both subpaths of $R$ and replace $x_ip$, instead of $x_{i+1}q$, by the
fixed path through the interior of $D_i$. Compare
Figure~\ref{fig:contraction}(a) and~(c). The cyclic order on
$b,d,x_0,\ldots,x_m$ is unchanged, but the vertices inside $D_i$ now
occur between $x_i$ and $p$ instead of $x_{i+1}$ and $q$. This gives
an additional cycle. If all $t_i=0$, then $G$ and $G'$ are double
wheels, and equality follows from the formula for $F$.
\end{proof}

Henceforth, let $G$ be a minimum counterexample to
Theorem~\ref{thm:main}, let $n=|V(G)|$, and let
$\Vfour=\{v\in V(G):d_G(v)=4\}$. For this $G$, we use the fixed order
$\prec$ on $E(G)$ and the weights $w(e)$ of Section~\ref{sec:count}.

\begin{lemma}\label{lem:four}
The set $\Vfour$ is independent, and every separating 4-cycle of $G$
has exactly one vertex on one side.
\end{lemma}
\begin{proof}
Suppose two vertices of $\Vfour$ are adjacent. Since $G$ is not a
double wheel, Lemma~\ref{lem:contraction} and the minimality of $G$
give $h(G)>F(n-1)+4n-14=F(n)$, a contradiction. Thus $\Vfour$ is
independent.

Let $C$ be a separating 4-cycle of $G$. By 4-connectivity, each
component of $G-C$ has all four vertices of $C$ as neighbors. By
planarity, no two such components lie on the same side of $C$. Thus
both sides are nonempty, and $C$ is induced since every triangle is
facial. If each side contained at least two vertices, both near
triangulations bounded by $C$ would satisfy the hypotheses of
Lemma~\ref{lem:lwy}, since the degrees of their interior vertices are
unchanged. This contradicts Lemma~\ref{lem:separatingcycle}.
\end{proof}

\section{Separating 5-cycles}\label{sec:fivecycles}

We show that every induced 5-cycle of $G$ has at most three vertices
on one side. We first rule out the case of exactly four vertices on
one side. We then apply Lemma~\ref{lem:separatingcycle} to rule out
the case of at least five vertices on each side.

We begin with two observations about a near triangulation $T$ with
no separating triangles and an induced outer 5-cycle $C$. Suppose
that $T$ has at least three interior vertices and that each induced
4-cycle encloses at most one vertex. Let $Z_T=\{v\in V(C):d_T(v)=3\}$.

First, if the two neighbors $b,d$ of $v$ on $C$ have a common
interior neighbor $z$, then $v\in Z_T$. Indeed, if $vz\in E(T)$,
then the triangles $bvzb,dvzd$ bound faces. Otherwise, $bvdzb$
is an induced 4-cycle and thus encloses exactly one vertex,
the unique interior neighbor of $v$.

Second, no interior vertex is adjacent to four vertices of $C$.
If it were adjacent to all five, it would be the only interior
vertex. If it were adjacent to exactly four, the triangular faces
along the corresponding three consecutive edges of $C$ would
leave an induced 4-cycle enclosing at least two vertices. It follows
that $Z_T$ is independent, since two adjacent vertices of $Z_T$
would have the same interior neighbor. Moreover, replacing $v\in Z_T$
on $C$ by its interior neighbor gives an induced 5-cycle bounding
$T-v$.

By Lemma~\ref{lem:four}, both observations apply to each of the two
discs bounded by an induced 5-cycle of $G$ with at least three
vertices on each side. We shall also use the following bound on
the degree sum in Section~\ref{sec:mainproof}.

\begin{lemma}\label{lem:fourinterior}
Let $G$ be a minimum counterexample to Theorem~\ref{thm:main}.
If $uw\in E(G)$, $d_G(u),d_G(w)\ge5$, and $u,w$ have $k$ common
neighbors of degree 4, then $d_G(u)+d_G(w)\ge10+k$.
Moreover, no induced 5-cycle of $G$ has exactly four vertices on
one side.
\end{lemma}
\begin{proof}
Suppose that the degree sum inequality fails. Then $k=1$ or $2$.
Let $U$ be the subgraph induced by $u,w$ and their $k$ common
neighbors of degree 4. The neighbors of $u$ and those of $w$
outside $U$ induce paths of orders $d_G(u)-1-k$ and
$d_G(w)-1-k$, respectively. These paths meet only at a common end
if $k=1$ and are disjoint if $k=2$. For each common neighbor of
degree 4, its two neighbors other than $u,w$ are adjacent. The edge
between them joins the corresponding ends of the two paths.
Together, the paths and these edges form a cycle $C$ of length
$d_G(u)+d_G(w)-4-k\le5$ enclosing precisely $U$.

Since $n\ge26$, each side of $C$ contains at least two vertices.
By Lemma~\ref{lem:four}, $C$ has length five and is induced, since
a chord would give a 4-cycle with at least two vertices on each
side. Let $A,T$ be the two discs bounded by $C$, where $A-C=U$.
Let $r=|V(U)|=k+2$ and $m=|V(T-C)|=n-5-r\ge17$.
Figure~\ref{fig:switch} shows the two possibilities for $A$.

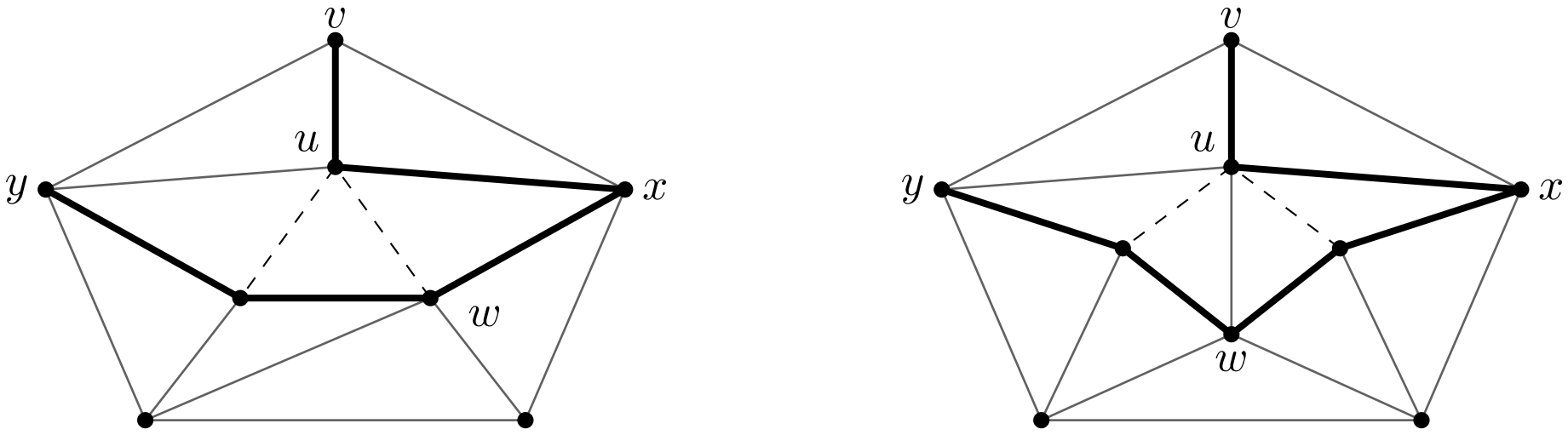
\begin{figure}[ht]
\centering
\begin{tikzpicture}[x=1pt,y=1pt,every node/.style={font=\small,inner sep=.6pt},
   graph/.style={line width=.5pt,black!62},
   hp/.style={line width=1.5pt,line join=round,line cap=round}]
\foreach \i in {0,1}{
 \begin{scope}[xshift=\i*198pt]
   \coordinate (v) at (0,46);
   \coordinate (x) at (64,13); \coordinate (y) at (-64,13);
   \coordinate (p) at (42,-38); \coordinate (q) at (-42,-38);
   \coordinate (a) at (0,18);
   \draw[graph] (v)--(x)--(p)--(q)--(y)--cycle (y)--(a)--(x) (v)--(a);
   \ifnum\i=0
     \coordinate (b) at (21,-11); \coordinate (d) at (-21,-11);
     \node[xshift=12pt,yshift=-4pt] at (b) {$w$};
     \draw[graph] (b)--(d) (x)--(b)--(p) (b)--(q)--(d)--(y);
     \draw[hp] (v)--(a)--(x)--(b)--(d)--(y);
   \else
     \coordinate (b) at (24,0); \coordinate (c) at (0,-19);
     \coordinate (d) at (-24,0);
     \node[below=3pt] at (c) {$w$};
     \draw[graph] (b)--(c)--(d) (a)--(c)
       (x)--(b)--(p)--(c)--(q)--(d)--(y);
     \draw[hp] (v)--(a)--(x)--(b)--(c)--(d)--(y);
     \fill (c) circle (1.8pt);
   \fi
   \draw[dashed] (b)--(a)--(d);
   \node[above left=2.7pt] at (a) {$u$};
   \foreach \j in {x,y,v,a,b,d,p,q} \fill (\j) circle (1.8pt);
   \node[above=2pt] at (v) {$v$};
   \node[right=3pt] at (x) {$x$}; \node[left=3pt] at (y) {$y$};
 \end{scope}
}
\end{tikzpicture}
\caption{The two possibilities for $A$ in Lemma~\ref{lem:fourinterior}.
The dashed edges are $e_x,e_y$. The path in bold is obtained by
inserting $x$ on $e_x$, deleting $e_y$, and joining the resulting
ends to $v$ and $y$.}
\label{fig:switch}
\end{figure}

Let $R$ be the outer cycle of $U$. For each vertex $x$ of $C$
with two neighbors in $U$, let $e_x$ be the edge of $R$ joining
them. Each edge of $R$ occurs exactly once as $e_x$. As
Figure~\ref{fig:switch} shows, any two vertices of $C$ have
neighbors joined by an edge of $R$. Deleting this edge from $R$
and extending the resulting path at both ends gives $p_A(x,y)\ge1$
for all distinct $x,y\in V(C)$.

To count these paths, consider an edge of $R$ whose ends have
$i,j$ neighbors on $C$, respectively. After deleting this edge,
we can extend the resulting path in $ij-1$ ways to distinct ends
on $C$, since the ends of the deleted edge have exactly one common
neighbor on $C$. If $r=4$, the two remaining Hamiltonian paths of
$U$ join the vertices not incident with the diagonal. Each extends
in four ways. Hence
\[
 \sum_{\{x,y\}\subset V(C)}p_A(x,y)
 =\begin{cases}8+2\cdot5& (r=3),\\
 2\cdot5+2\cdot3+2\cdot4&(r=4)
 \end{cases}
 =6r.
\]

We next count Hamiltonian $x$--$y$ paths in $T$ that include the
other three vertices of $C$. We claim that there are at least $m$
such paths for any distinct $x,y\in V(C)$. If $xy\in E(C)$, this
follows from Corollary~\ref{cor:outeredge} by deleting $xy$.
Otherwise, write $C=xvyabx$. By symmetry, we may assume that
$b\notin Z_T$, since $Z_T$ is independent.
The outer cycle of $T-x$ consists of $vyab$ and the path induced
by $N_T(x)$. Every chord of this cycle joins $y$ to an interior
neighbor $t$ of $x$, since a chord incident with $a$ would imply
$b\in Z_T$. The disc on the side of $yt$ containing $v$ is a
triangle if $vt\in E(T)$ and a triangulated quadrilateral otherwise.
Indeed, in the latter case $xvytx$ is an induced 4-cycle enclosing
exactly one vertex. See Figure~\ref{fig:smallcycles}.

\begin{figure}[!ht]
\centering
\begin{tikzpicture}[x=1pt,y=1pt,every node/.style={font=\small,inner sep=.6pt},
  graph/.style={line width=.55pt,black!65},
  cycle edge/.style={line width=1.55pt,line cap=round,line join=round}]
\foreach \j in {0,1,2}{
 \begin{scope}[xshift=\j*144pt]
  \coordinate (x) at (-62,0); \coordinate (v) at (-22,36);
  \coordinate (y) at (54,30); \coordinate (a) at (54,-30);
  \coordinate (b) at (-22,-36); \coordinate (r) at (-5,-22);
  \coordinate (s) at (-17,14); \coordinate (t) at (2,-3);
  \ifcase\j
    \fill[black!12] (x)--(v)--(y)--(t)--cycle;
  \or
    \fill[black!12] (v)--(y)--(s)--cycle;
  \else
    \fill[black!12] (v)--(y)--(t)--(s)--cycle;
  \fi
  \draw[graph] (v)--(y)--(a)--(b)--(r)--(t)--(s)--cycle
               (s)--(y)--(t);
  \ifcase\j
    \draw[graph] (v)--(x)--(b) (s)--(x)--(t) (x)--(r);
    \fill (x) circle (1.8pt);
    \node[left=3pt] at (x) {$x$};
  \or
    \draw[cycle edge] (v)--(y)--(s)--cycle;
  \else
    \draw[cycle edge] (v)--(y)--(t)--(s)--cycle;
  \fi
  \foreach \w in {v,y,a,b,r,s,t} \fill (\w) circle (1.8pt);
  \node[above=3pt] at (v) {$v$}; \node[right=3pt] at (y) {$y$};
  \node[right=3pt] at (a) {$a$}; \node[below=3pt] at (b) {$b$};
  \node[above right=4pt] at (s) {$s$}; \node[below right=3pt] at (t) {$t$};
 \end{scope}
}
\end{tikzpicture}
\caption{In Lemma~\ref{lem:fourinterior}, suppose $yt$ is a chord of
the outer cycle of $T-x$ and $vt\notin E(T)$. On the left, $s$ is
the only vertex inside $xvytx$. In $T-x$, the only cycles through
$vy$ on the side of $yt$ containing $v$ are $vysv$ and $vytsv$,
shown in bold. The rest of $T$ is omitted.}
\label{fig:smallcycles}
\end{figure}
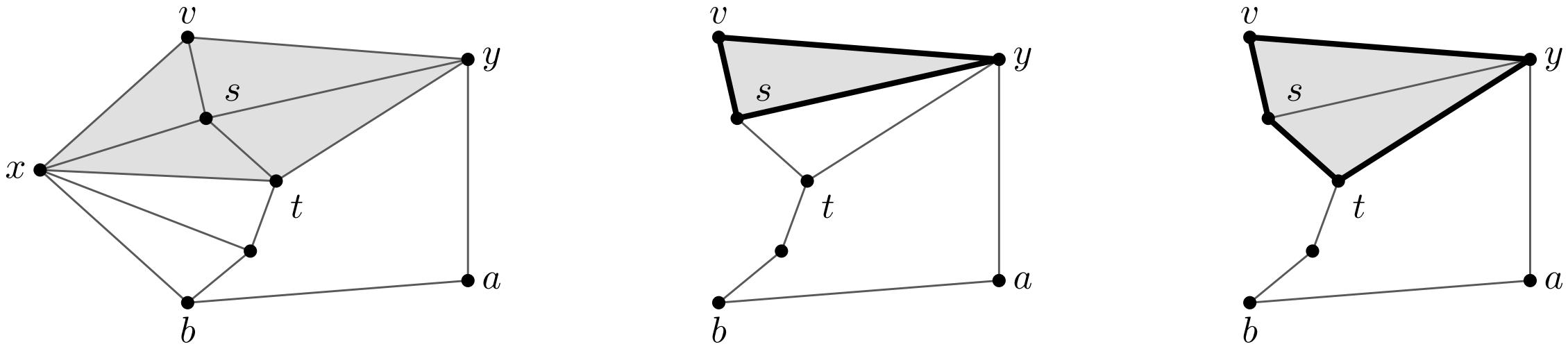

By Lemma~\ref{lem:outercomponents}(i), every non-Hamiltonian outer
Tutte cycle of $T-x$ through $vy$ lies in one of these nested
discs. The largest such disc, if any, contains at most two cycles
through $vy$, namely the triangle incident with $vy$ and possibly
a quadrilateral. By Corollary~\ref{cor:outeredge}, there are at least
$|V(T-x)|-2=m+2$ outer Tutte cycles through $vy$, of which at least
$m$ are Hamiltonian. Deleting $vy$ from each Hamiltonian cycle and
adding $xv$ proves the claim. In particular, when $xy\notin E(C)$,
we obtain $m$ paths starting with $xv$, after interchanging $x,y$
if necessary.

Fix one path counted by $p_A(x,y)$ for each pair of distinct
vertices $x,y$ on $C$.
As in Lemma~\ref{lem:separatingcycle}, in each Hamiltonian cycle
of $T^+$ replace the path of length two through the added vertex
by the fixed path with the same ends. This gives $h(T^+)$ distinct
Hamiltonian cycles of $G$. For each of the $6r-10$ remaining
choices, we can join the chosen path to any of the $m$ Hamiltonian
$x$--$y$ paths in $T$.

We now count cycles on which the vertices of $U$ do not occur
consecutively. In each drawing in Figure~\ref{fig:switch}, there
are at least two pairs of nonadjacent vertices $x,y$ on $C$ for
which both $e_x,e_y$ exist. For each such pair, choose the notation
so that the $m$ paths above start with $xv$, where $v$ is the
common neighbor of $x,y$ on $C$. In $R$, replace $e_x$ by the path
of length two through $x$ and delete $e_y$. One end of the resulting
path is the common neighbor of $v,y$ in $U$. Join this end to $v$
and the other to $y$. Delete $x$ from each of the $m$ paths in $T$
and join the resulting $v$--$y$ path to the one just obtained in $A$.

On each new cycle, $x$ is the only vertex of $C$ whose two neighbors
on the cycle lie in $U$. Of the two vertices $v,y$ with exactly one
such neighbor, only $v$ is adjacent to $x$ on $C$. Thus the cycle
determines both the pair and the path, so we obtain at least $2m$
new cycles. Hence
\[
 h(G)-h(T^+)\ge(6r-8)m>2(r-1)(2m+r+5)=F(n)-F(n-r+1),
\]
contrary to minimality. This proves the degree sum inequality.

Finally, suppose that an induced 5-cycle encloses a graph $B$ on
four vertices. By Euler's formula,
$\sum_{v\in V(B)}d_G(v)=14+|E(B)|\le19$, since $G$ contains no
$K_4$. As the 5-cycle is induced, $B$ is connected. If $B$ is a
tree, the degrees of its vertices in $G$ are $4,4,4,5$. The three vertices
of degree 4 would then form an independent set on the 5-cycle
induced by the neighbors of the fourth vertex, which is impossible.
Thus $B$ contains a triangle, since all its finite faces are
triangular. Each triangle has degree sum at least 15 by the
inequality just proved and the independence of $\Vfour$.
Hence $|E(B)|=5$ and each triangle omits a vertex of degree 4.
The ends of the diagonal then have degree sum 11 and two common
neighbors of degree 4, a contradiction.
\end{proof}

It remains to consider the case of at least five vertices on
each side. We first show how to find a second Hamiltonian cycle
through three prescribed outer edges. A wheel with a rim of
length four shows that the exception in the next lemma is necessary.

\begin{figure}[!ht]
\centering
\begin{tikzpicture}[x=1pt,y=1pt,every node/.style={font=\small,inner sep=.6pt},
  graph/.style={line width=.5pt,black!58},
  used/.style={line width=1.55pt,line cap=round,line join=round},
  prescribed/.style={used,dash pattern=on 3pt off 2.8pt}]
\foreach \j in {0,1}{
 \begin{scope}[xshift=\j*197pt]
  \coordinate (a) at (-27,36); \coordinate (b) at (27,36);
  \coordinate (c) at (54,0);   \coordinate (d) at (27,-36);
  \coordinate (e) at (-27,-36);\coordinate (f) at (-54,0);
  \coordinate (x) at (0,0);
  \fill[black!14] (x)--(d)--(e)--cycle;
  \draw[graph] (a)--(b)--(c)--(d)--(e)--(f)--cycle;
  \foreach \w in {a,b,c,d,e,f} \draw[graph] (x)--(\w);
  \draw[prescribed] (b)--(c) (d)--(e) (f)--(a);
  \draw[used] (e)--(f);
  \ifnum\j=0
    \draw[used] (a)--(x)--(b) (c)--(d);
  \else
    \draw[used] (a)--(b) (c)--(x)--(d);
  \fi
  \foreach \w in {a,b,c,d,e,f,x} \fill (\w) circle (1.8pt);
  \foreach \w in {a,b} \node[above=3pt] at (\w) {$\w$};
  \foreach \w in {d,e} \node[below=3pt] at (\w) {$\w$};
  \node[left=3pt] at (f) {$f$}; \node[right=3pt] at (c) {$c$};
  \node[above=6pt] at (x) {$x$};
 \end{scope}
}
\end{tikzpicture}
\caption{The dashed edges form $F$ in Lemma~\ref{lem:threeedges}.
On the left, the shaded face $xde$ meets the three paths $axb,cd,ef$
of $D-F$. Here $A=axb$, $P=ab$, and $R=cdef$. On the right, $x$ lies
on $Q=cxdef$, so the path $A$ is replaced by the single edge $ab$.}
\label{fig:threepaths}
\end{figure}
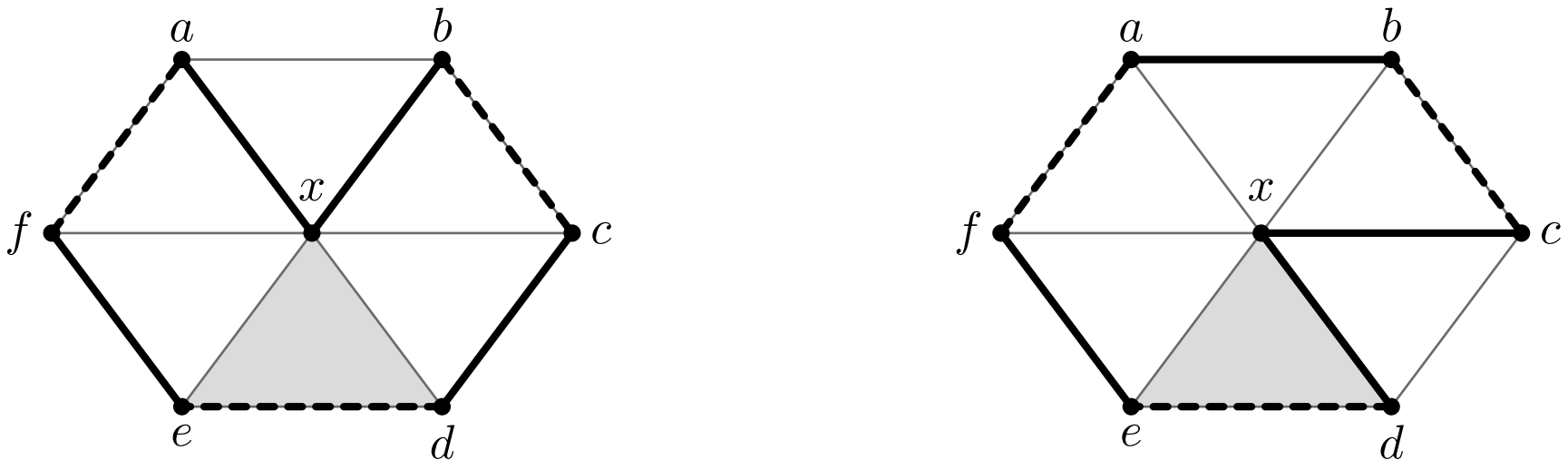

\begin{lemma}\label{lem:threeedges}
Let $T$ be a near triangulation with no separating triangles and
with induced outer cycle $C$ of length at least 4. Let
$F\subseteq E(C)$ with $|F|\le3$. Unless $F$ consists of three
consecutive edges of $C$, there are at least two Hamiltonian cycles
of $T$ containing $F$.
\end{lemma}
\begin{proof}
Choose a Hamiltonian cycle $D$ containing $F$ by Theorem~\ref{thm:ty}
and Lemma~\ref{lem:span}. If $|F|\le2$, we can prescribe an additional
edge of $C$ missed by $D$ to obtain a second cycle. Thus we may
assume that $|F|=3$ and that the three edges are not consecutive.

Mark every edge of $T$ joining distinct paths of $D-F$.
By planarity, the vertices of $C$ occur in cyclic order on $D$.
Thus $C-F$ and $D-F$ induce the same partition of $V(C)$, so the
marked outer edges are precisely the three edges of $F$.

Count incidences between marked edges and finite faces. Each of the
three marked outer edges contributes one incidence, and every other
marked edge contributes two. Hence the total is odd, so some finite
face has an odd number of marked edges. A triangular face has
$0$, $2$, or $3$ marked edges according as its vertices lie on
one, two, or three paths of $D-F$. Thus some finite face meets
all three paths.

Since $C$ is induced, this face has an interior vertex $x$.
If at least two of its vertices are interior, we can choose $x$
with three neighbors outside its path in $D-F$. Indeed, the third
vertex of the other face incident with the edge joining two
interior vertices lies outside the path of at least one of them,
giving that vertex a third such neighbor.

Let $A$ be the path of $D-F$ containing $x$, and let $P$ be the
path of $C-F$ with $V(P)=V(A)\cap V(C)$. We seek a cycle through
$F$ on which the path corresponding to $P$ has a different vertex set.
Since the three edges of $F$ are not consecutive, $R=C-P$ has
length at least two. It lies in a block $B$ of $T-P$, since each
internal vertex of $R$ retains all its neighbors and they induce
a path. By Theorem~\ref{thm:thomassen}, choose an outer Tutte path
$Q$ in $B$ joining the ends of $R$ and containing the edge of $F$ on $R$.
As in Lemma~\ref{lem:extend}, every finite face of $B$ is a face
of $T$. Since $R$ is induced, $V(R)\subseteq V(Q)$ by
Lemma~\ref{lem:outercomponents}(ii).

By Lemma~\ref{lem:extend}(i), $T-Q$ has a Hamiltonian path between
the ends of $P$. Join it to $Q$ by the other two edges of $F$.
See Figure~\ref{fig:threepaths}.
To see that the resulting cycle differs from $D$, suppose that
$V(T-Q)=V(A)$. By Lemma~\ref{lem:extend}(ii), $x$ has at most two
neighbors on $Q$, none internal to $R$. By our
choice of $x$, it is the only interior vertex of the chosen face.
The other two vertices therefore form an edge of $R$. At least one
end of this edge is internal to $R$, a contradiction.
\end{proof}

The exception in the following theorem is necessary. If three
outer vertices have a common interior neighbor of degree 4,
deleting them leaves this neighbor with degree one. Hence no
Hamiltonian path in the resulting graph joins the two remaining
outer vertices.

\begin{theorem}\label{thm:pentagon}
Let $T$ be a near triangulation with no separating triangles and
induced outer 5-cycle $C$. Suppose that each induced 4-cycle
encloses at most one vertex and $T$ contains a subgraph of minimum
degree at least 4. Then $p_T(x,y)\ge2$ for any distinct $x,y\in V(C)$
unless the three vertices of $C-\{x,y\}$ have a common interior
neighbor of degree 4.
\end{theorem}
\begin{proof}
Choose a counterexample $T$ of minimum order and let $x,y$ be a pair
for which the assertion fails. Then $T$ has at least three interior
vertices. Otherwise, a subgraph of minimum degree at least 4 would
meet $C$ and hence contain all of $C$. Two consecutive outer vertices
would then have two common interior neighbors, which is impossible.

We first show that $Z_T$ is disjoint from $N_T[x]\cup N_T[y]$.
Otherwise, by symmetry, some $v\in Z_T$ lies in
$N_T[x]\setminus\{y\}$. Let $z$ be its unique interior neighbor.
Replacing $v$ by $z$ gives the induced outer 5-cycle of $T-v$.
All the hypotheses still hold, since no cycle gains an interior
vertex and the subgraph of minimum degree at least 4 avoids $v$.
Each interior vertex of $T-v$ retains its degree, since $z$ is
now on the boundary. Moreover, $xz\in E(T)$, as follows from the
face incident with $xv$ if $x\ne v$. No path counted by $p_{T-v}(z,y)$
contains $x$. Adding $xz$ to each such path gives
$p_{T-v}(z,y)\le p_T(x,y)\le1$.

By minimality, the vertices of $C-\{v,y\}$ have a common interior
neighbor of degree 4 in $T-v$ and hence in $T$. Thus $v\ne x$.
These three vertices form a path on $C$, since they lie on the
4-cycle induced by the neighbors of their common neighbor. By the
first observation of this section, the middle vertex of this path
belongs to $Z_T$. In particular, $vy\in E(C)$, so $xvy$ is a
subpath of $C$. Interchanging $x,y$ gives the same conclusion for
$C-\{v,x\}$. The middle vertices of the two paths are adjacent
and both belong to $Z_T$, a contradiction.

Let $R$ be the shorter $x$--$y$ path on $C$ and write the other
as $xu_1\ldots u_jy$. Let $P_i$ be the path induced by the neighbors
of $u_i$ in $T-C$. Successive paths meet only at their common end.
If $j=3$ and a common vertex of $P_1,P_3$ is not adjacent to $u_2$,
it forms an induced 4-cycle with $u_1u_2u_3$. The unique vertex
inside this cycle would be a common neighbor of $u_1,u_2,u_3$
of degree 4. Thus, if $P_1$ and $P_3$ meet, their common vertex
is the only vertex of $P_2$.

It follows that $J=T-\{u_1,\ldots,u_j\}$ has outer cycle $R\cup X$, where
$X=xP_1\cdots P_jy$. The paths $P_i$ remain induced when we extend
the first and last paths to $x,y$, respectively, since consecutive
outer vertices have exactly one common interior neighbor. No chord
of the outer cycle of $J$ has an end on $R$. Indeed, such a chord
would give two nonconsecutive vertices of $C$ a common interior
neighbor. The intervening vertex, however, is equal or adjacent
to $x$ or $y$ and hence does not belong to $Z_T$.

For each chord $ab$, consider the disc bounded by $ab$ and $aXb$.
Retain the maximal such discs, which have pairwise disjoint
interiors. Each $aXb$ has a common end of two successive paths
$P_i$ as an internal vertex, so there are at most $j-1$ retained
discs.

Replace each of these discs by its chord (cf.\ Dillencourt~\cite{Dill}).
The resulting outer cycle is induced and has length at least four.
Indeed, it contains $R$ and the neighbors of $x,y$ on $X$, which
are distinct since no interior vertex has four neighbors on $C$.
Prescribe the edges of $R$ and the retained chords. Since the longer
arc of the 5-cycle has one more edge than it has internal vertices,
there are at most
$|E(R)|+j-1=3$ prescribed edges. If there are three,
they are not consecutive, since $R$ has at most two edges and
no retained chord meets $R$. By Lemma~\ref{lem:threeedges}, there
are two Hamiltonian cycles containing all the prescribed edges.
See Figure~\ref{fig:expandchords}.

\begin{figure}[!ht]
\centering
\begin{tikzpicture}[x=1pt,y=1pt,every node/.style={font=\small,inner sep=.6pt},
   graph/.style={line width=.55pt,black!62},
   used/.style={line width=1.55pt,line cap=round,line join=round}]
\foreach \j/\shift in {0/0,1/134,2/238,3/342}{
 \begin{scope}[xshift=\shift pt]
   \coordinate (x) at (-38,-32); \coordinate (y) at (38,-32);
   \coordinate (a) at (-33,1);   \coordinate (c) at (33,1);
   \coordinate (s) at (-20,24);  \coordinate (t) at (20,24);
   \coordinate (b) at (0,13);    \coordinate (z) at (0,-11);
   \ifnum\j=0
     \coordinate (u1) at (-61,14); \coordinate (u2) at (0,55);
     \coordinate (u3) at (61,14);
     \fill[black!18] (a)--(s)--(b)--cycle (b)--(t)--(c)--cycle;
     \draw[graph] (x)--(u1)--(u2)--(u3)--(y)--(x)
       (a)--(u1)--(s)--(u2)--(t)--(u3)--(c) (u2)--(b);
     \foreach \i in {1,2,3} \fill (u\i) circle (1.75pt);
     \node[left=2pt] at (u1) {$u_1$};
     \node[above=3pt] at (u2) {$u_2$};
     \node[right=2pt] at (u3) {$u_3$};
   \fi
   \draw[graph] (x)--(a)--(b)--(c)--(y);
   \foreach \w in {x,a,b,c,y} \draw[graph] (z)--(\w);
   \ifnum\j=1\else
     \draw[graph] (a)--(s)--(b)--(t)--(c);
     \foreach \w in {s,t} \fill (\w) circle (1.75pt);
   \fi
   \ifcase\j
     \draw[line width=.9pt] (a)--(b)--(c);
   \or
     \draw[used] (x)--(y) (a)--(b)--(c);
   \or
     \draw[used] (x)--(z)--(a)--(s)--(b)--(t)--(c)--(y);
   \or
     \draw[used] (x)--(a)--(s)--(b)--(t)--(c)--(z)--(y);
   \fi
   \foreach \w in {x,y,a,b,c,z} \fill (\w) circle (1.75pt);
   \foreach \w in {x,y} \node[below=3pt] at (\w) {$\w$};
   \node[below=4pt] at (z) {$z$};
   \ifnum\j=0
     \node at (-41,-2) {$a$}; \node at (41,-2) {$c$};
     \node at (-27,29) {$s$}; \node at (27,29) {$t$};
     \node at (6,23) {$b$};
   \else
     \node[left=3pt] at (a) {$a$}; \node[right=3pt] at (c) {$c$};
     \node[above=3pt] at (b) {$b$};
     \ifnum\j>1
       \node[above=3pt] at (s) {$s$}; \node[above=3pt] at (t) {$t$};
     \fi
   \fi
 \end{scope}
}
\end{tikzpicture}
\caption{An example in Theorem~\ref{thm:pentagon} with $R=xy$,
$P_1=as$, $P_2=sbt$, and $P_3=tc$. Deleting $u_1,u_2,u_3$ and
replacing the shaded triangles by $ab,bc$ gives the wheel with
the three prescribed edges in bold. The two Hamiltonian cycles
through these edges are obtained from the rim by replacing either
$xa$ by $xza$ or $cy$ by $czy$. Expanding $ab,bc$ and deleting $xy$
gives the two paths on the right.}
\label{fig:expandchords}
\end{figure}
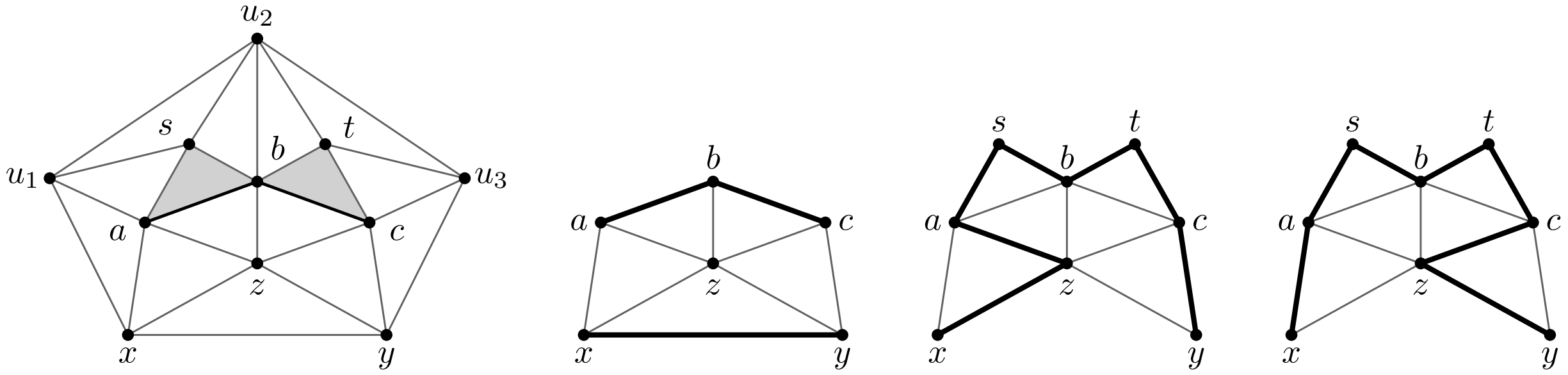

In each retained disc, prescribe $ab$ and one edge of $aXb$ at
each common end of successive paths $P_i$ internal to $aXb$.
Again, there are at most three prescribed edges. By
Theorem~\ref{thm:ty}, the disc has an outer Tutte cycle through
these edges. This cycle contains the ends of each induced subpath
forming $aXb$ and hence is Hamiltonian by Lemma~\ref{lem:outercomponents}.
Deleting $ab$ gives a Hamiltonian $a$--$b$ path. In both cycles,
replace each chord by the corresponding path and delete the edges
and internal vertices of $R$. The resulting paths are both counted
by $p_T(x,y)$, a contradiction.
\end{proof}

\begin{corollary}\label{lem:fivecycles}
In a minimum counterexample to Theorem~\ref{thm:main}, every induced
5-cycle has at most three vertices on one side.
\end{corollary}
\begin{proof}
Suppose otherwise. By Lemma~\ref{lem:fourinterior}, we may choose
an induced 5-cycle $C$ with at least five vertices on each side
and with $|V(C)\cap\Vfour|$ maximum. By Lemma~\ref{lem:separatingcycle},
one of the discs $T$ bounded by $C$ satisfies $p_T(x,y)\le1$ for
some $x,y$. Starting with $T$, delete outer vertices of degree 3
one at a time until none remain. Each deletion leaves an induced
outer 5-cycle with at least five vertices inside by
Lemma~\ref{lem:fourinterior}. Hence the remaining subgraph has
minimum degree at least 4.

Applying Theorem~\ref{thm:pentagon} to $T$, we conclude that the
three vertices of $C-\{x,y\}$ have a common interior neighbor $z$
of degree 4. These vertices form a path on $C$. Replacing its
middle vertex by $z$ gives an induced 5-cycle with more vertices
of degree 4, since $\Vfour$ is independent. By
Lemma~\ref{lem:fourinterior}, the new cycle still has at least five
vertices on each side, a contradiction.
\end{proof}

\section{Outer Tutte cycles and Hamiltonian paths}\label{sec:neighborhoods}

Recall that $G$ is a minimum counterexample to Theorem~\ref{thm:main}.
Let $W=V(G)\setminus\Vfour$ and fix $u\in W$ for the rest of this section.
Let $d=d_G(u)$, $L=G[N(u)]$, and $K=G-N[u]$. For each $v\in V(L)$,
the ends of $L-v$ are the two common neighbors of $u,v$. We construct
a path in $\mathcal P_{uv}$ by replacing certain edges of $L-v$
with paths having the same ends. The sets of internal vertices of
these paths partition $V(K)$, and one of the paths contains all
vertices of an outer Tutte cycle of $K$.

Draw $G$ so that $u$ lies in the infinite face of $K$. For each
$i\in V(L)$, let $P_i=G[N(i)\cap V(K)]$, and for each $ij\in E(L)$,
let $z_{ij}$ be the common neighbor of $i,j$ other than $u$.
Since $G[N(i)]$ is an induced cycle, $P_i$ is an induced path of
length $d_G(i)-4$. Its ends are the vertices $z_{ij}$ corresponding
to the two neighbors $j$ of $i$ on $L$. If two nonconsecutive
vertices of $L$ have a common neighbor in $K$, then together with
this neighbor and $u$ they form a separating 4-cycle.
By Lemma~\ref{lem:four}, one side of this cycle contains a single
vertex. It lies between the two vertices on $L$, has degree 4,
and is adjacent to their common neighbor in $K$. Since $d\ge5$,
there is only one such intervening vertex. Hence the neighbors
on $L$ of any vertex of $K$ are consecutive. There are at most
three, since four consecutive neighbors would give two adjacent
vertices of degree 4.

\begin{figure}[!ht]
\centering
\begin{tikzpicture}[x=1pt,y=1pt,every node/.style={font=\small,inner sep=.7pt},
   link/.style={black!65,line width=.5pt},
   rim/.style={line width=.7pt},
   path edge/.style={line width=1.6pt,line cap=round}]
  \foreach \w/\X in {i/40,j/120,a/200,z/240,b/280}
    \coordinate (\w) at (\X,38);
  \foreach \k in {0,...,8} \coordinate (d\k) at (40*\k,0);
  \fill[black!10] (d0)--(i)--(d2)--cycle (d2)--(j)--(d4)--cycle;
  \draw[rim] (-24,38)--(344,38) (-24,0)--(d0) (d4)--(344,0);
  \draw[link] (-12,38)--(d0) (d8)--(332,38)
    (d0)--(i)--(d2)--(j)--(d4)--(a)--(d6)--(b)--(d8)
    (i)--(d1) (j)--(d3) (a)--(d5) (z)--(d6) (b)--(d7);
  \draw[path edge] (d0)--(d2);
  \draw[path edge,dash pattern=on 4pt off 2.8pt] (d2)--(d4);
  \fill (-12,38) circle (1.8pt) (332,38) circle (1.8pt);
  \foreach \w in {i,j,a,z,b}{
    \fill (\w) circle (1.8pt);
    \node[above=3pt] at (\w) {$\w$};}
  \foreach \k in {0,...,8} \fill (d\k) circle (1.8pt);
  \node[below=3pt] at (d2) {$z_{ij}$};
  \node[below=3pt] at (d6) {$c$};
  \node at (-37,38) {$L$}; \node at (-37,0) {$D$};
\end{tikzpicture}
\caption{Part of the region between $L$ and $D$. The paths $P_i$
(solid) and $P_j$ (dashed) meet at $z_{ij}$. On the right,
$P_z$ consists of the single vertex $c=z_{az}=z_{zb}$, so
$d_G(z)=4$.}
\label{fig:boundarypaths}
\end{figure}
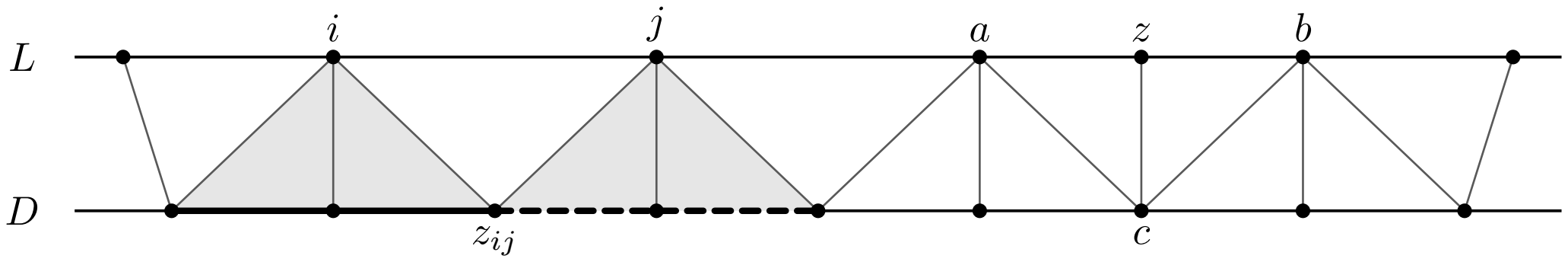

Thus successive paths $P_i,P_j$ meet only at $z_{ij}$. Two
nonsuccessive paths can meet only at a common end, in which case
a trivial path lies between them. At least three of the paths
are nontrivial since $\Vfour$ is independent. Hence their union
is a cycle $D$. The faces incident with $L$ on the side opposite
$u$ triangulate the region between $L$ and $D$. Thus $K$ is a
near triangulation with outer cycle $D$ (see Figure~\ref{fig:boundarypaths}).
Each edge of $D$ lies on a unique path $P_i$, and $i$ is the third
vertex of the face incident with that edge outside $D$.
Each vertex of $D$ is $z_{ij}$ for at most two edges $ij$ of $L$.
Since $n=1+d+|V(K)|$ and $d\le2|V(D)|$, we have
$|V(K)|\ge(n-1)/3$ and hence $|V(K)|\ge9$.

The next lemma describes the components missed by an outer Tutte
cycle of $K$ of length at least five. We shall use the position of
an interior vertex common to all such cycles to identify the edge
of $L-v$ replaced by a path through the vertices of the cycle.

\begin{figure}[!ht]
\centering
\begin{tikzpicture}[x=1pt,y=1pt,every node/.style={font=\small,inner sep=.65pt},
   graph/.style={line width=.6pt,black!65},
   used/.style={line width=1.5pt,line join=round,line cap=round}]
\foreach \k in {0,1}{
 \begin{scope}[xshift=\k*201pt]
  \coordinate (s) at (-18,44); \coordinate (t) at (18,44);
  \coordinate (x) at (-38,20); \coordinate (y) at (38,20);
  \coordinate (a) at (62,0);   \coordinate (d) at (-62,0);
  \coordinate (b) at (33,-21); \coordinate (c) at (-33,-21);
  \coordinate (r) at (0,-40);  \coordinate (h) at (0,0);
  \ifnum\k=0
    \fill[black!10] (x)--(t)--(y)--cycle;
    \fill[black!25] (x)--(s)--(t)--cycle;
  \fi
  \draw[graph] (x)--(s)--(t)--(y)--(a)--(b)--(r)--(c)--(d)--cycle
               (x)--(t) (x)--(y) (b)--(c);
  \foreach \w in {x,y,a,b,c,d} \draw[graph] (h)--(\w);
  \ifnum\k=0
    \draw[line width=.95pt] (x)--(s)--(t)--(y)--cycle (x)--(t);
    \draw[used] (s)--(t);
  \else
    \draw[used] (x)--(y)--(a)--(h)--(b)--(c)--(d)--cycle;
  \fi
  \foreach \w in {x,y,a,b,c,d,r,s,t,h} \fill (\w) circle (1.8pt);
  \ifnum\k=1
    \foreach \w in {s,t,r} \draw[fill=white,line width=.8pt] (\w) circle (2.4pt);
  \fi
  \foreach \w in {s,t} \node[above=3pt] at (\w) {$\w$};
  \node[above left=2.5pt] at (x) {$x$};
  \node[above right=2.5pt] at (y) {$y$};
  \node[below=3pt] at (r) {$r$};
  \node[above=4pt] at (h) {$h$};
 \end{scope}
}
\end{tikzpicture}
\caption{On the left, the shaded discs contain $st$ and avoid $h$.
The triangle $xstx$ cut off by $xt$ lies in the quadrilateral
$xstyx$ cut off by $xy$. On the right, the bold cycle $Z$ contains
$N[h]$. The components of $K-Z$ are the edge $st$ and the
isolated vertex $r$.}
\label{fig:nested}
\end{figure}
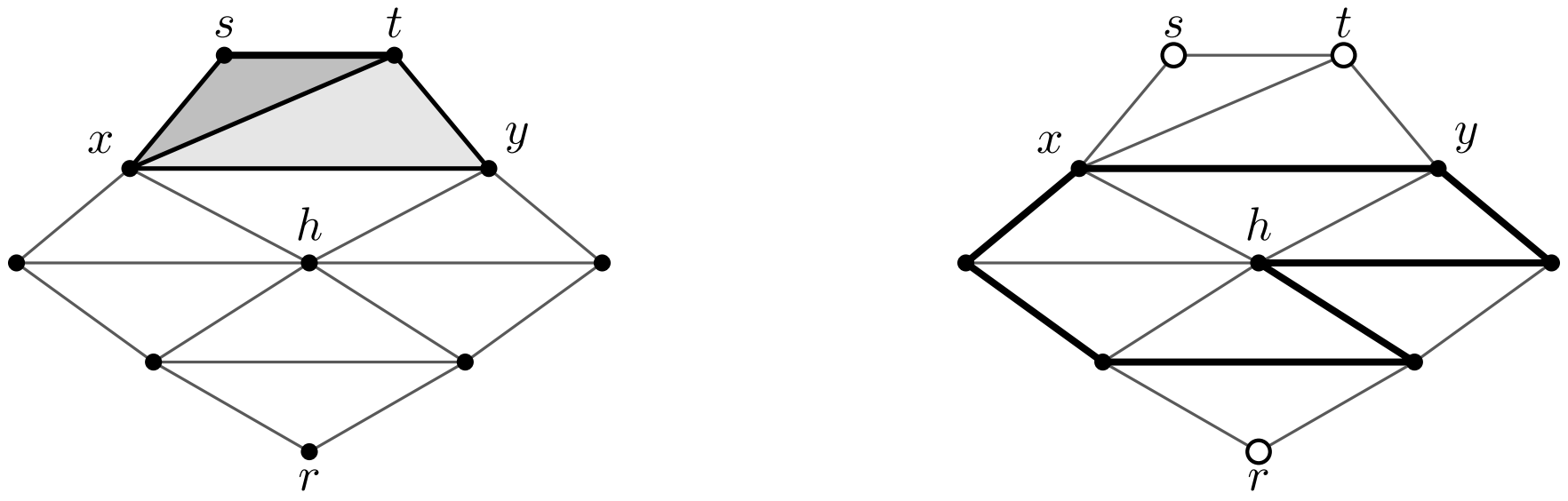

\begin{lemma}\label{lem:chords}
Let $K=G-N[u]$ have outer cycle $D$, where $u\in W$.
Then $K$ has an interior vertex, and the following statements hold.
\begin{conditions}
\item Each edge of $D$ belongs to at most two outer Tutte cycles
of $K$ of length at most four.
\item Every outer Tutte cycle $Z$ of $K$ of length at least five
contains every interior vertex of $K$ together with all its neighbors.
Each component of $K-Z$ is either a single vertex of degree two in
$K$ or an edge of $D$ with one end of degree two in $K$.
\end{conditions}
\end{lemma}
\begin{proof}
We claim that every chord $xy$ of $D$ cuts off one or two vertices
of $K$, all on $D$, and that their neighbors on $L$ lie on a
subpath of $L$ of length at most two. Since each $P_i$ is induced,
$x,y$ have no common neighbor on $L$. Choose neighbors $a,b$ on $L$
of $x,y$, respectively (see Figure~\ref{fig:cutoff}).

If $ab\in E(L)$, then $xabyx$ separates the internal vertices of
the two $x$--$y$ paths on $D$. The side containing $u$ also contains
$L-\{a,b\}$. Hence the other side contains just one vertex by
Lemma~\ref{lem:four}. If $ab\notin E(L)$, then $xaubyx$ is an
induced 5-cycle. By Corollary~\ref{lem:fivecycles}, one side
contains at most three vertices, at least one of which lies on $L$.
Thus at most two lie in $K$. They must lie on $D$, since an
$x$--$y$ path on $D$ with only one internal vertex forms a facial
triangle with $xy$. If there are two such vertices, all their
neighbors on $L$ lie on the $a$--$b$ path of length two on this
side. If there is only one, the claim follows from the bound on
the number of its consecutive neighbors given above.

\begin{figure}[!ht]
\centering
\begin{tikzpicture}[x=1pt,y=1pt,every node/.style={font=\small,inner sep=.6pt},
  link/.style={black!58,line width=.55pt},
  boundary/.style={line width=1.5pt,line cap=round,line join=round},
  arc edge/.style={line width=.9pt}]
\foreach \k in {0,1}{
 \begin{scope}[xshift=\k*213pt]
  \coordinate (u) at (0,57);
  \coordinate (a) at (-58,29); \coordinate (b) at (58,29);
  \coordinate (x) at (-58,-26); \coordinate (y) at (58,-26);
  \ifnum\k=0
    \coordinate (r) at (0,1);
    \fill[black!10] (x)--(a)--(b)--(y)--cycle;
    \draw[link] (a)--(u)--(b) (a)--(r)--(b);
    \draw[arc edge] (x)--(r)--(y);
    \draw[boundary] (x)--(a)--(b)--(y)--cycle;
    \node[below=4pt] at (r) {$r$};
  \else
    \coordinate (c) at (0,29); \coordinate (r) at (-15,4);
    \coordinate (s) at (27,-9);
    \fill[black!10] (x)--(a)--(u)--(b)--(y)--cycle;
    \draw[link] (u)--(c)--(r) (a)--(r)--(b)--(s)--(x);
    \draw[arc edge] (a)--(c)--(b) (x)--(r)--(s)--(y);
    \draw[boundary] (x)--(a)--(u)--(b)--(y)--cycle;
    \foreach \w in {c,s} \fill (\w) circle (1.8pt);
    \node[above right=3pt] at (c) {$c$};
    \node at (-16,-5) {$r$}; \node at (36,-5) {$s$};
  \fi
  \foreach \w in {u,a,b,x,y,r} \fill (\w) circle (1.8pt);
  \node[above=3pt] at (u) {$u$};
  \foreach \w in {a,x} \node[left=3pt] at (\w) {$\w$};
  \foreach \w in {b,y} \node[right=3pt] at (\w) {$\w$};
 \end{scope}
}
\end{tikzpicture}
\caption{The chord $xy$ of $D$ in Lemma~\ref{lem:chords}.
On the left, $ab\in E(L)$ and $xabyx$ encloses only $r\in V(D)$.
On the right, $ab\notin E(L)$ and $xaubyx$ encloses three
vertices, $c$ on $L$ and $r,s$ on $D$.}
\label{fig:cutoff}
\end{figure}
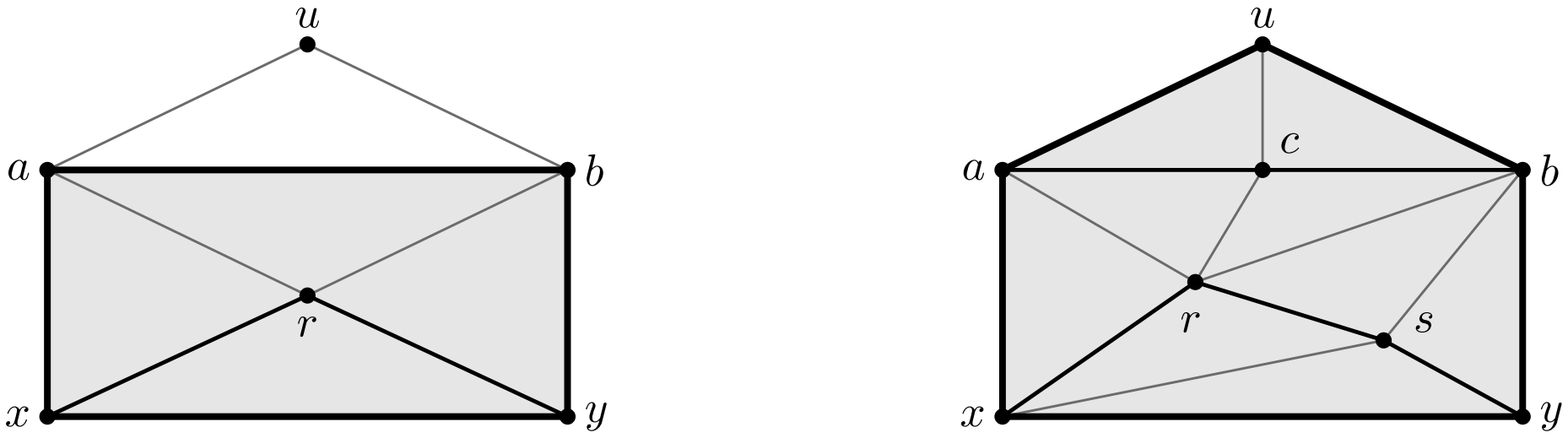

Suppose $K-D=\emptyset$. Choose a chord $xy$ that cuts off as
many vertices as possible on its smaller side, and let $xyz$
be the face on the other side. If $xz$ is a chord, its side
containing $y$ also contains all the vertices cut off by $xy$.
By the choice of the chord, this must be the larger side.
The same argument applies to $yz$. Thus at most two vertices lie
beyond each edge of $xyz$, so $|V(K)|\le9$.
Each of $x,y,z$ is $z_{ij}$ for at most two edges $ij$ of $L$.
By the claim, for each edge of $xyz$ there are at most two edges
$ij$ of $L$ for which $z_{ij}$ lies beyond that edge.
Hence $d\le12$ and $n\le22$, a contradiction.

Fix $h\in V(K-D)$. Every triangle of $K$ bounds a finite face
since $G$ is 4-connected. By Lemma~\ref{lem:outercomponents}(i),
each component missed by an outer Tutte cycle $Z$ is cut off by
a chord of $D$. If $h\in V(Z)$, then $N[h]\subseteq V(Z)$, since
the only neighbors of a missed component on $Z$ are the ends of
a chord. In particular, $Z$ has length at least five. Each missed component lies
in a disc cut off on the side away from $h$, either a triangle
or a triangulated quadrilateral. In either case, one
vertex off the chord has degree two in $K$.

If $Z$ misses $h$, consider the chord cutting off the component
of $K-Z$ containing $h$. Then $Z$ lies in the opposite disc and
has length at most four. For a fixed outer edge $st$, all such
discs containing $st$ are nested by planarity
(see Figure~\ref{fig:nested}). The largest of these discs, if any,
contains at most two cycles through $st$, namely the triangle
at $st$ and possibly a quadrilateral. This proves (i) and (ii).
\end{proof}

Let $v\in V(L)$ and let $Z$ be an outer Tutte cycle of $K$ of
length at least five. Once we have included $V(Z)$ by replacing one
edge of $L-v$, we need a further edge of $L-v$ for
each component of $K-Z$. By Lemma~\ref{lem:chords}(ii), each such
component contains a vertex $r$ of degree two in $K$. Since
$d_G(r)\ge4$, its neighbors on $L$ form a path of order two or
three. If $rv\notin E(G)$, this path lies in $L-v$. We can then
include $r$ by replacing an edge $ab$ of this path with $arb$.
For a component of order two, we use a path of length three.

\begin{lemma}\label{lem:pathcollections}
Let $v\in V(L)$ have no neighbor of degree two in $K$. If $p$ is
the number of ordered pairs $(i,j)$ with $ij\in E(L-v)$ and
$d_G(i)\ge5$, then $w(uv)\ge p(n-d-4)$.
In particular, $w(uv)\ge3(n-5)$ if $p\ge4$, and $w(uv)\ge4(n-5)$
if $p\ge6$.
\end{lemma}
\begin{proof}
For each of the $p$ pairs, we construct a family of paths in
$\mathcal P_{uv}$ that meets at least $n-d-4$ classes, counting
both relations. We shall show that no class meets two families.
Fix a pair $(i,j)$ and direct $X=L-v$ so that $i$ precedes $j$.
Let $t=z_{ij}$. Since $d_G(i)\ge5$, the path $P_i$ has an edge
$st$ incident with $t$. Thus $ijt$ and $ist$ bound faces.
For each outer Tutte cycle $Z$ of $K$ of length at least five
through $st$, replace $ij$ in $X$ with the path obtained by adjoining
$is,tj$ to $Z-st$. We include the remaining vertices of $K$ without
changing the order of the vertices of $Z$ on this path
(see Figure~\ref{fig:paths}).

\begin{figure}[ht]
\centering
\begin{tikzpicture}[x=1pt,y=1pt,every node/.style={font=\small,inner sep=1pt},
  link/.style={line width=.5pt,black!55},
  old/.style={line width=.65pt,dash pattern=on 3pt off 2pt},
  new/.style={line width=1.4pt,line join=round,line cap=round}]
\begin{scope}
  \coordinate (i) at (22,70); \coordinate (j) at (94,70);
  \coordinate (s) at (10,37); \coordinate (t) at (80,37);
  \draw[link] (i)--(t);
  \draw[old] (i)--(j) (s)--(t);
  \draw[new] (0,70)--(i)--(s) .. controls (21,0) and (69,0) .. (t)--(j)--(117,70);
  \foreach \v in {0.215,0.5,0.785}{
    \path (s) .. controls (21,0) and (69,0) .. (t)
          node[pos=\v,fill=black,circle,inner sep=0pt,minimum size=3.6pt] {};
  }
  \node[below=2pt] at (45,9.25) {$h$};
  \foreach \a in {i,j,s,t} \fill (\a) circle (1.8pt);
  \node[above=2pt] at (i) {$i$};
  \node[above=2pt] at (j) {$j$};
  \node[left=3pt] at (s) {$s$};
  \node[right=3pt] at (t) {$t$};
  \node at (45,27.5) {$Z-st$};
\end{scope}
\begin{scope}[xshift=151pt]
  \coordinate (a) at (17,70); \coordinate (b) at (89,70);
  \coordinate (r) at (53,41);
  \coordinate (x) at (8,10); \coordinate (y) at (98,10);
  \draw[link] (a)--(x)--(r)--(y)--(b) (x)--(y);
  \draw[old] (a)--(b);
  \draw[new] (-2,70)--(a)--(r)--(b)--(108,70);
  \foreach \a in {a,b,x,y,r} \fill (\a) circle (1.8pt);
  \node[above=2pt] at (a) {$a$};
  \node[above=2pt] at (b) {$b$};
  \node[below=3pt] at (r) {$r$};
\end{scope}
\begin{scope}[xshift=292pt]
  \coordinate (c) at (8,70); \coordinate (a) at (53,70);
  \coordinate (b) at (107,70); \coordinate (r) at (46,43);
  \coordinate (p) at (81,27);
  \coordinate (x) at (8,10); \coordinate (y) at (107,10);
  \draw[link] (c)--(x)--(r)--(c) (r)--(b)--(y)--(p)--(x)--(y);
  \draw[old] (a)--(b);
  \draw[new] (-5,70)--(c)--(a)--(r)--(p)--(b)--(121,70);
  \foreach \a in {a,b,x,y,c,r,p} \fill (\a) circle (1.8pt);
  \node[above=2pt] at (a) {$a$};
  \node[above=2pt] at (b) {$b$};
  \node at (32,43.5) {$r$};
  \node at (95,29) {$r'$};
\end{scope}
\end{tikzpicture}
\caption{Replacing edges of $L-v$. In the first drawing, the path
$Z-st$ places an interior vertex $h$ of $K$ between $i$ and $j$.
The other two drawings show how to include a component of $K-Z$.
The dashed edges are deleted, and the resulting paths are shown in bold.}
\label{fig:paths}
\end{figure}
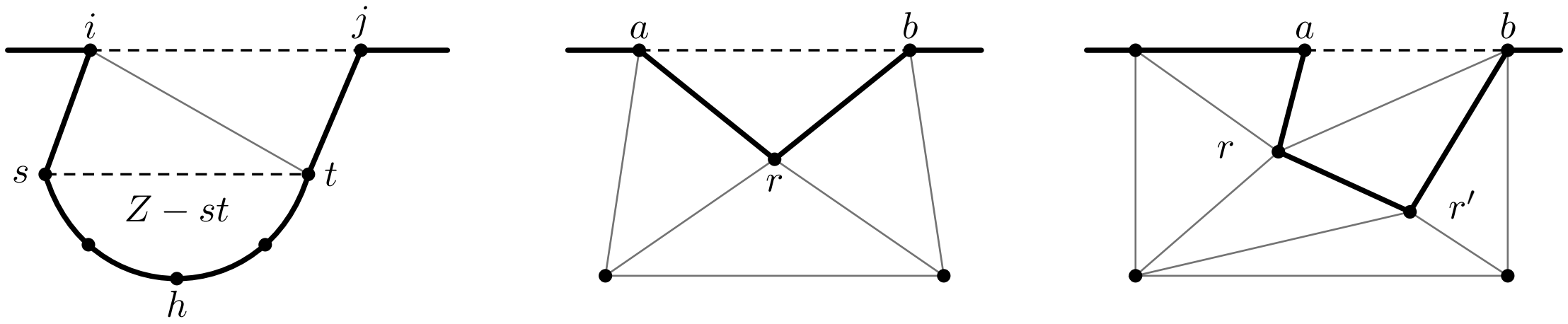

By Lemma~\ref{lem:chords}(ii), each component of $K-Z$ consists
of a vertex $r$ with $d_K(r)=2$ and possibly a neighbor $r'$ on $D$.
Since $r$ is not adjacent to $v$, the neighbors of $r$ on $L$
form a nontrivial subpath of $X$. If the component consists of
$r$ alone, replace any edge $ab$ of this subpath with $arb$.
Otherwise, let $b$ be the third vertex of the face incident with
$rr'$ outside $D$. Choose a neighbor $a$ of $b$ on this subpath
and replace $ab$ with $arr'b$. Use the same replacement whenever
the same component occurs. Since $z_{ab}=r$, distinct components
use distinct edges. None uses $ij$, since $z_{ij}=t\in V(Z)$.
The resulting path is Hamiltonian in $G-\{u,v\}$.

In the order induced by each path on $V(K)$, the vertices of
$Z-st$ occur in order from $s$ to $t$. Each missed component
appears before $s$ or after $t$ according as its edge $ab$
precedes or follows $ij$ on $X$. These orders are therefore of
the form required in Lemma~\ref{lem:order}. For the shorter
outer Tutte cycles through $st$, retain the choices already made
for recurring components and make any permitted choices for the
others. Lemma~\ref{lem:order} gives $|V(K)|-3$ edges
satisfying~\eqref{eq:compare}. By Lemma~\ref{lem:chords}(i),
discarding the cycles of length at most four removes at most two
orders. By the observation preceding Lemma~\ref{lem:classes}, at
least $|V(K)|-5$ edges still satisfy~\eqref{eq:compare}. Directing
the paths as in $\mathcal P_{uv}$ preserves agreement and
disagreement within the family. Thus, by Lemma~\ref{lem:classes},
this family meets at least $|V(K)|-3=n-d-4$ classes, counting both
relations.

To show that no class meets two families, it suffices to find
a pair of nonadjacent vertices on which every path in one family
disagrees with every path in the other. Fix $h\in V(K-D)$. In
the family corresponding to $(i,j)$, the vertex $h$ lies between
$i$ and $j$ by Lemma~\ref{lem:chords}(ii). Thus families
corresponding to distinct edges of $X$ disagree on $h$ and a vertex
of $X$ between the two edges. These vertices are nonadjacent since
$h$ is an interior vertex of $K$.

It remains to compare the families corresponding to $(i,j)$ and
$(j,i)$. In both families, $t=z_{ij}$. Reading from
$i$ toward $j$, we encounter $t$ last among the vertices of $Z$
in the first family and first in the second. Every such $Z$
contains $N[h]$. If $th\notin E(G)$, the families disagree on $t,h$.
Otherwise, $t$ has exactly two neighbors on the cycle induced by
$N(h)$, which has length at least four. Thus the families disagree
on $t$ and a nonneighbor of $t$ on this cycle
(see Figure~\ref{fig:pathorders}).

\begin{figure}[!ht]
\centering
\begin{tikzpicture}[x=1pt,y=1.075pt,every node/.style={font=\small,inner sep=.6pt},
  link/.style={line width=.48pt,black!50},
  omitted/.style={line width=.7pt,dash pattern=on 2.8pt off 2.2pt},
  path edge/.style={line width=1.5pt,line join=round,line cap=round}]
\foreach \k/\pair in {0/{(j,k)},1/{(i,j)},2/{(j,i)}}{
 \begin{scope}[xshift=\k*152pt]
  \coordinate (i) at (-33,56); \coordinate (j) at (0,56);
  \coordinate (k) at (33,56);  \coordinate (h) at (0,0);
  \foreach \r/\X/\Y in {0/-16/31,1/-41/23,2/-55/12,3/-55/-12,
    4/-41/-23,5/-16/-31,6/16/-31,7/41/-23,8/55/-12,9/55/12,
    10/41/23,11/16/31}{
    \coordinate (v\r) at (\X,\Y);
    \draw[link] (h)--(v\r);}
  \draw[link] (v1)--(i)--(v0)--(j)--(v11)--(k)--(v10) (v5)--(v6);
  \draw[path edge] (v1)--(v2)--(v3)--(v4)--(v5)--(h)
    --(v6)--(v7)--(v8)--(v9)--(v10)--(v11);
  \ifcase\k
    \draw[omitted] (j)--(k) (v0)--(v11);
    \draw[path edge] (i)--(j)--(v0)--(v1) (v11)--(k);
  \or
    \draw[omitted] (i)--(j) (v1)--(v0);
    \draw[path edge] (i)--(v1) (v11)--(v0)--(j)--(k);
  \else
    \draw[omitted] (i)--(j) (v0)--(v11);
    \draw[path edge] (i)--(v0)--(v1) (v11)--(j)--(k);
  \fi
  \foreach \w in {i,j,k}{
    \fill (\w) circle (1.8pt);
    \node[above=3pt] at (\w) {$\w$};}
  \foreach \r in {0,...,11} \fill (v\r) circle (1.65pt);
  \fill (h) circle (1.8pt);
  \node[above=7pt] at (h) {$h$};
  \node[above=5pt] at (v0) {$t$};
  \node[below=3pt] at (v6) {$w$};
  \node at (0,-50) {$\pair$};
 \end{scope}
}
\end{tikzpicture}
\caption{Three families in Lemma~\ref{lem:pathcollections}, where
$ijk$ is a subpath of $X$ and $t=z_{ij}$. Dashed edges are deleted.
Follow the bold paths from $i$ to $k$. On the first, $j$ precedes
$h$, and on the other two, $h$ precedes $j$. On the second, $w$
precedes $t$, and on the third, $t$ precedes $w$. Neither $hj$ nor
$tw$ is an edge of $G$.}
\label{fig:pathorders}
\end{figure}
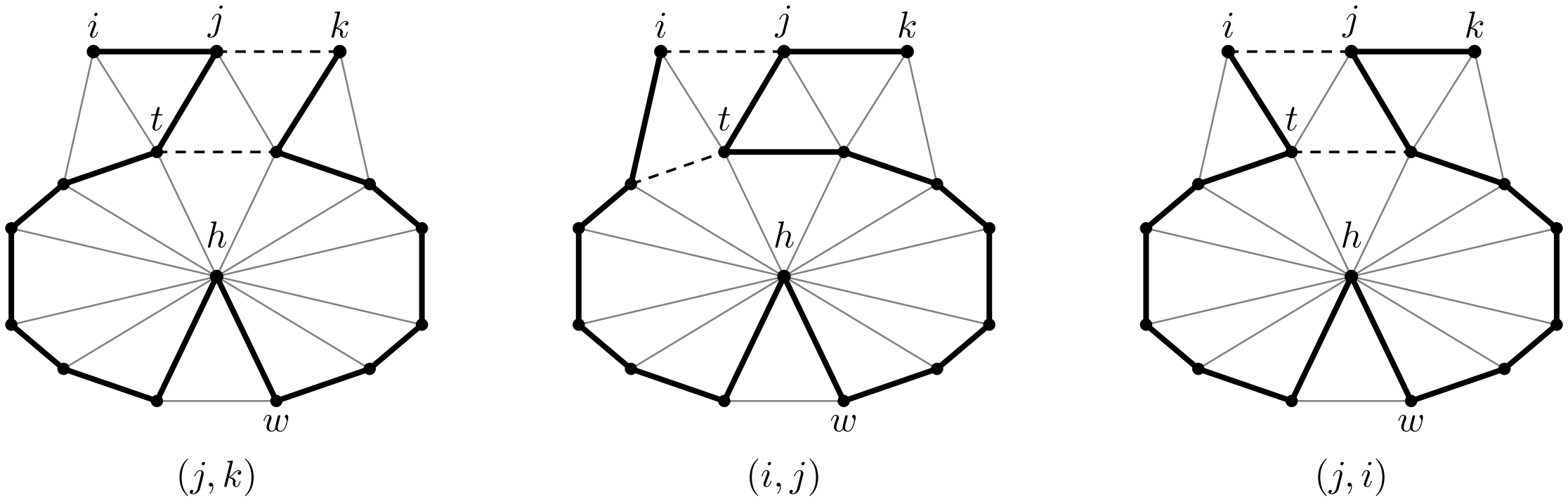

Summing over the $p$ families gives $w(uv)\ge p(n-d-4)$. Since
$\Vfour$ is independent, each edge of $X$ contributes at least
one ordered pair, so $p\ge d-2$.
Also, $n-d-4=|V(K)|-3\ge6$. If $p\ge a$ for $a=4$ or $6$, then
$p$ and $n-d-4$ are both at least $a$, and their sum is at least
$n-6$. Hence their product is at least $a(n-6-a)$, which gives
the two stated bounds since $n\ge26$.
\end{proof}

For an edge incident with a vertex of degree 4, we can apply
Lemma~\ref{lem:order} directly, even when the hypothesis of
Lemma~\ref{lem:pathcollections} fails.

\begingroup\samepage
\begin{lemma}\label{lem:degreefour}
For each $z\in N(u)\cap\Vfour$, we have $w(uz)\ge n-3$.
\end{lemma}
\begin{proof}
Let $G[N(z)]=aubca$. Thus $azb$ is a subpath of $L$ and $P_z$
consists of $c$, as in Figure~\ref{fig:boundarypaths}. Since
$d_G(u)\ge5$, $z$ is the only common neighbor of $a,b$ on $L$.
As shown at the start of this section, every common neighbor of
$a,b$ in $K$ is adjacent to $z$ and hence is $c$. Thus
$(G-\{u,z\})+ab$ is a near triangulation with induced outer cycle
$(L-z)+ab$, and its only new triangle $abca$ is facial.
By Lemma~\ref{lem:span}, deleting $ab$ from the outer Tutte cycles
through $ab$ gives precisely the Hamiltonian $a$--$b$ paths in
$G-\{u,z\}$. Apply Lemma~\ref{lem:order} at $ab$. Since $a$ is
always first and $b$ always last, both are isolated in the forest.
The remaining tree spans $G-\{u,z,a,b\}$, and its $n-5$ edges
satisfy~\eqref{eq:compare} in the given order.
Thus $w(uz)\ge(n-5)+2=n-3$ by Lemma~\ref{lem:classes}.
\end{proof}
\endgroup

\section{Proof of Theorem~\ref{thm:main}}\label{sec:mainproof}

Let $G$ be a minimum counterexample on $n\ge26$ vertices with
$h(G)$ Hamiltonian cycles. By Lemma~\ref{lem:four},
$\Vfour=\{x:d_G(x)=4\}$ is independent. Let $W=V(G)\setminus\Vfour$
and let $C_x$ denote the cycle $G[N(x)]$ for each $x\in V(G)$.

For an edge $uv$ with common neighbors $a,b$, recall that $w(uv)$
is the sum of the numbers of classes of Hamiltonian $a$--$b$ paths in
$G-\{u,v\}$ under the two relations of Section~\ref{sec:count}. We may assume
$u\in W$. By Lemma~\ref{lem:chords}, $G-N[u]$ has an interior vertex,
which has no neighbor on either zigzag path $auvb,avub$.
Thus, by Theorem~\ref{thm:weights} and the choice of $G$,
\[
 \sum_{e\in E(G)}w(e)\le 2(h(G)-1)<4(n-2)(n-4)<4n(n-5).
\]
Give each edge $e$ charge $w(e)$ and each vertex charge zero.
Taking $n-5$ as one unit, we redistribute the charge in two rounds
so that each vertex has at least four units and each edge has
nonnegative charge (see Figure~\ref{fig:count}).

\medskip\noindent\begin{minipage}{\linewidth}
\textbf{Round 1.}
Each edge with an end in $\Vfour$ sends all its charge to that end.
For each $xy\in E(G[W])$, consider one end at a time, say $x$.
Let $k=|N(x)\cap\Vfour|$. Then $xy$ sends to $x$
\begin{conditions}
\item two units if every vertex of $\Vfour$ on $C_x$ is at distance
at least three from $y$ on $C_x$, or
\item $2k$ units if $d_G(x)=5$, $k\ge1$, and $y$ is adjacent on
$C_x$ to all $k$ neighbors of $x$ in $\Vfour$.
\end{conditions}
In all other cases, $xy$ sends no charge to $x$.

\medskip\noindent\textbf{Round 2.}
If $z\in\Vfour$ has $t$ neighbors of degree at least six, it sends
two units to each of them.
\end{minipage}

\begin{figure}[!ht]
\centering
\begin{tikzpicture}[x=1pt,y=1pt,every node/.style={font=\small,inner sep=1pt},
  base/.style={line width=.5pt,black!70},
  used/.style={line width=1.55pt,line cap=round},
  four/.style={circle,inner sep=0pt,minimum size=5pt,draw,line width=.7pt,fill=white}]
\foreach \j/\d/\first/\second in
 {0/4/{\ge4+2t}/{-2t},1/5/{2+2}/0,2/5/4/0,3/6/2/2,4/6/0/{2+2}}{
  \begin{scope}[xshift=\j*80pt]
  \coordinate (o) at (0,0);
  \foreach \i in {1,...,\d}{
    \coordinate (a\i) at ({90+360*(\i-1)/\d}:23pt);
    \draw[base] (o)--(a\i);
  }
  \draw[base] (a1) \foreach \i in {2,...,\d}{--(a\i)} --cycle;
  \ifcase\j
    \foreach \i in {1,...,4} \draw[used] (o)--(a\i);
  \or
    \draw[used] (a2)--(o)--(a5);
  \or
    \draw[used] (o)--(a1);
  \or
    \draw[used] (o)--(a1);
  \fi
  \foreach \i in {1,...,\d} \fill (a\i) circle (1.65pt);
  \fill (o) circle (1.65pt);
  \ifcase\j
    \node[four] at (o) {};
    \node[above right=3pt] at (o) {$z$};
    \node[above=2pt] at (a1) {$y$};
    \node[below=2pt] at (a3) {$x$};
    \fill (0,-15)--(-3.2,-8)--(0,-9.6)--(3.2,-8)--cycle;
  \or
    \node[four] at (a1) {};
    \node[below=4pt] at (o) {$x$};
  \or
    \node[four] at (a2) {}; \node[four] at (a5) {};
    \node[below=4pt] at (o) {$x$};
  \or
    \node[four] at (a4) {};
    \fill (0,-8)--(-3.2,-15)--(0,-13.4)--(3.2,-15)--cycle;
    \node[right=5pt] at (o) {$x$};
  \or
    \node[four] at (a1) {}; \node[four] at (a4) {};
    \foreach \s in {-1,1}
      \fill (0,\s*8)--(-3.2,\s*15)--(0,\s*13.4)--(3.2,\s*15)--cycle;
    \node[right=5pt] at (o) {$x$};
  \fi
  \node at (0,-45) {$\first$};
  \node at (0,-59) {$\second$};
  \end{scope}
}
\draw[line width=.5pt] (-88,-36)--(357,-36);
\node[anchor=west] at (-87,-45) {Round 1};
\node[anchor=west] at (-87,-59) {Round 2};
\end{tikzpicture}
\caption{Change in charge at the central vertex. Open circles denote
vertices of degree 4. Bold edges send charge in Round 1, and arrows
indicate transfers in Round 2. Only one of the $t$ transfers from $z$
is shown.}
\label{fig:count}
\end{figure}

\medskip\noindent\textbf{Vertices of degree at least five.}
Let $x\in W$ and $k=|N(x)\cap\Vfour|$. If $k=0$, every edge
incident with $x$ sends two units to $x$ by (i). We may therefore
assume $k\ge1$.

If $d_G(x)=5$, then $k\le2$ since $\Vfour$ is independent.
If $k=1$, let $y_1,y_2$ be the two neighbors on $C_x$ of its unique
vertex in $\Vfour$. By (ii), the edges $xy_1,xy_2$
each send two units to $x$. If $k=2$, the two vertices of $\Vfour$
on $C_x$ have a common neighbor $y$ on $C_x$, so $xy$ sends four
units to $x$ by (ii).

If $d_G(x)\ge6$, then $x$ receives $2k$ units in Round 2.
This suffices when $k\ge2$. If $k=1$, some vertex $y$ on $C_x$
is at distance three from the unique vertex of $\Vfour$ on $C_x$.
Thus $xy$ sends two units to $x$ in Round 1 by (i).

\medskip\noindent\textbf{Edge weights.}
For $y\in W$ and $v\in N(y)$, let $p(y,v)$ be the number of ordered
pairs $(i,j)$ with $ij\in E(C_y-v)$ and $i\in W$. By
Lemma~\ref{lem:pathcollections}, if $v$ has no neighbor of degree
two in $G-N[y]$, then
\[
 w(yv)\ge3(n-5)\quad\text{if }p(y,v)\ge4,\qquad
 w(yv)\ge4(n-5)\quad\text{if }p(y,v)\ge6.
\]
Each edge of $C_y-v$ is counted once for each end in $W$, so
$p(y,v)\ge d_G(y)-2$ since $\Vfour$ is independent. Each internal
vertex in $W$ contributes two to this count, and each end in $W$
contributes one. Thus $p(y,v)$ is even if the two common neighbors
of $y,v$, which are the ends of this path, are both in $W$ or both
in $\Vfour$.

\medskip\noindent\textbf{Vertices of degree 4.}
Let $z\in\Vfour$ have $t$ neighbors of degree at least six.
By Lemma~\ref{lem:degreefour}, each edge incident with $z$ sends
at least one unit to $z$. For each of these $t$ neighbors $x$,
let $y$ be the vertex opposite $x$ on $C_z$. We show that $zy$
sends at least three units to $z$.

Indeed, $x$ is the only neighbor of $z$ in $G-N[y]$. As shown in
Section~\ref{sec:neighborhoods}, $x$ has at most three neighbors
on $C_y$, so its degree in $G-N[y]$ is at least $d_G(x)-3\ge3$.
Both common neighbors of $y,z$ lie in $W$, so $p(y,z)$ is even
and at least three. Thus $p(y,z)\ge4$ and $w(zy)\ge3(n-5)$.
Distinct choices of $x$ give distinct vertices $y$. Hence $z$
receives at least $4+2t$ units in Round 1 and sends $2t$ units
in Round 2, leaving at least four units.

\begin{figure}[!ht]
\centering
\begin{tikzpicture}[x=1pt,y=1pt,every node/.style={font=\small,inner sep=1pt},
  four/.style={circle,inner sep=0pt,minimum size=5.3pt,draw,line width=.7pt,fill=white}]
\foreach \j in {0,1}{
  \begin{scope}[xshift=\j*202pt]
    \coordinate (x) at (-46,0);
    \coordinate (y) at (0,24);
    \coordinate (z) at (0,0);
    \coordinate (r) at (0,-24);
    \coordinate (s) at (46,0);
    \draw (y)--(x)--(r) (x)--(z);
    \ifnum\j=1
      \draw (y)--(s)--(r) (z)--(s);
      \fill (s) circle (1.7pt);
      \node[right=3pt] at (s) {$s$};
    \fi
    \draw[line width=1.5pt] (y)--(z)--(r);
    \foreach \a in {x,y,z,r} \fill (\a) circle (1.7pt);
    \node[left=3pt] at (x) {$x$};
    \node[above=2pt] at (y) {$y$};
    \node[below=4pt] at (r) {$r$};
    \ifnum\j=0
      \node[four] at (r) {};
      \node[right=3pt] at (z) {$z$};
      \node[align=left,anchor=west] at (19,0) {$d_G(r)=4$};
    \else
      \node[four] at (z) {};
      \node[above right=3pt] at (z) {$z$};
      \node[align=left,anchor=west] at (65,0) {$d_G(r)=5$\\$d_G(x)\ge6$};
    \fi
  \end{scope}
}
\end{tikzpicture}
\caption{The neighbors of $r$ on $C_y$ form $xz$ or $xzs$.
The bold path $yzr$ lies on $C_x$. In each case, the open circle
marks a vertex of degree 4 that prevents $xy$ from sending charge to $x$.}
\label{fig:obstruction}
\end{figure}
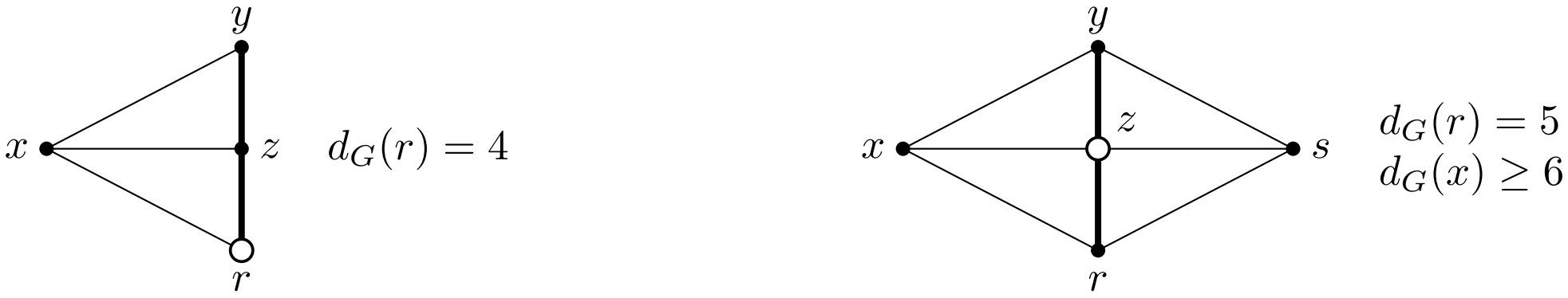

\medskip\noindent\textbf{Edges with both ends in $W$.}
Suppose $xy\in E(G[W])$ sends charge to $x$. We claim that
$x$ has no neighbor $r$ of degree two in $G-N[y]$. Otherwise, by
Section~\ref{sec:neighborhoods}, the neighbors of $r$ on $C_y$
form a path of order two or three. In the latter case, the middle
vertex has degree 4. Since $x\in W$, we may denote this path by
$xz$ or $xzs$. In either case, $yzr$ is a subpath of $C_x$
(see Figure~\ref{fig:obstruction}).

If the path is $xz$, then $d_G(r)=4$ and $r$ is at distance
two from $y$ on $C_x$, so neither (i) nor (ii) applies.
If the path is $xzs$, then $d_G(r)=5$ and $d_G(z)=4$.
In this case (i) fails since $yz\in E(C_x)$, and (ii) fails
since Lemma~\ref{lem:fourinterior} applied to $xr$ gives
$d_G(x)\ge6$. This proves the claim.

If $xy$ sends charge to $x$ by (i), then both common neighbors
of $x,y$ lie in $W$. Thus $p(y,x)\ge4$ by the same parity argument
as above, so $xy$ has at least three units. If $xy$ also sends
charge to $y$, it must do so by (i). Hence the first two and the
last two vertices of $C_y-x$ all lie in $W$. These four vertices
are distinct since $d_G(y)\ge5$, so $p(y,x)\ge1+2+2+1=6$ and
$xy$ has at least four units.

\begingroup
\interlinepenalty=10000
Finally, suppose $xy$ sends $2k$ units to $x$ by (ii). Then
$d_G(x)=5$, and $x,y$ have $k$ common neighbors in $\Vfour$.
Hence $d_G(y)\ge5+k$ by Lemma~\ref{lem:fourinterior}, so neither
(i) nor (ii) applies at $y$. If $k=1$, then $p(y,x)\ge d_G(y)-2\ge4$.
If $k=2$, then $p(y,x)\ge5$ and both ends of $C_y-x$ belong to
$\Vfour$, so $p(y,x)$ is even and hence at least six. In either
case, $xy$ has at least $2k$ units.\par
\endgroup

Thus $\sum_{e\in E(G)}w(e)\ge4n(n-5)$, a contradiction.\hfill$\qedsymbol$

\section*{Acknowledgments}

The authors proposed an approach to the Hakimi--Schmeichel--Thomassen
conjecture based on Corollary~\ref{cor:outeredge} in Section~\ref{sec:outeredge}
and Lemma~\ref{lem:contraction} in Section~\ref{sec:fourcycles}.
ChatGPT~6.3~Astra found proofs of both results and used them to settle
the conjecture. It also assisted the authors in drafting the manuscript, refining the exposition and formalizing the proofs in LEAN. The authors independently verified and finalized all arguments and take full responsibility for the mathematical content.

\end{document}